\documentclass[11pt,reqno,oneside]{amsart}
\usepackage[letterpaper,textwidth=6.08in,textheight=8.94in,headheight=14pt,headsep=17pt]{geometry}
\usepackage{mathtools,amssymb,booktabs,array}

\usepackage[unicode,hidelinks,bookmarksnumbered]{hyperref}
\hypersetup{pdfauthor={Shihao Shao},pdftitle={Affine entropy and the eighth problem of Busemann and Petty},pdfsubject={Convex geometry and affine entropy}}
\newtheorem{theorem}{Theorem}[section]
\newtheorem{lemma}[theorem]{Lemma}
\newtheorem{proposition}[theorem]{Proposition}

\theoremstyle{definition}

\theoremstyle{remark}

\numberwithin{equation}{section}
\newcommand{\R}{\mathbb R}
\newcommand{\E}{\mathbb E}
\newcommand{\Prob}{\mathbb P}
\newcommand{\sph}{\mathbb S^{n-1}}
\newcommand{\sg}{\sigma}
\newcommand{\vrel}{\mathcal V}
\newcommand{\A}{\mathfrak a}
\newcommand{\Ax}{\mathcal A}
\newcommand{\Jx}{\mathcal J}
\newcommand{\Rad}{\mathcal R}
\newcommand{\Cos}{\mathcal C}

\newcommand{\HS}{\mathrm{HS}}
\newcommand{\op}{\mathrm{op}}
\newcommand{\Id}{\mathrm{Id}}
\newcommand{\dd}{\,d}
\newcommand{\T}{\mathsf T}
\newcommand{\av}[1]{\langle #1\rangle}
\newcommand{\ip}[2]{\langle #1,#2\rangle}
\newcommand{\gr}{\nabla_{\!S}}
\newcommand{\lap}{\Delta_S}

\newcommand{\Vv}{\mathsf V}
\newcommand{\Dd}{\mathsf D}
\newcommand{\mi}{\mathrm i}
\newcommand{\bk}{\mathbb B}
\newcommand{\dif}{\mathrm d}
\newcommand{\en}{\mathrm e}
\newcommand{\one}{\mathbf 1}
\newcommand{\file}[1]{\texttt{\detokenize{#1}}}

\DeclareMathOperator{\Cov}{Cov}
\DeclareMathOperator{\Var}{Var}
\DeclareMathOperator{\tr}{tr}

\DeclareMathOperator{\tf}{tf}
\DeclareMathOperator{\vol}{vol}
\DeclareMathOperator{\Unif}{Unif}
\DeclareMathOperator{\proj}{proj}
\DeclareMathOperator{\sym}{Sym}

\allowdisplaybreaks[2]
\title[Affine entropy and the eighth Busemann--Petty problem]{Affine entropy and the eighth problem\\ of Busemann and Petty}
\author{Shihao Shao}
\email{shihao.shao@ntu.edu.sg, shaoshihao@pku.edu.cn}
\address{College of Computing and Data Science,
Nanyang Technological University, Singapore}
\begin{document}
\begin{abstract}
The eighth problem of Busemann and Petty asks whether an origin-symmetric convex body whose curvature function is proportional to the $(n+1)$st power of its central section function must be an ellipsoid. We answer this question affirmatively in every dimension $n\ge3$. We compare the entropy deficits of the body and its intersection body after separate linear normalizations. The equation supplies a lower bound through a mixed volume minimum and a containment in a scaled centroid body. In the opposite direction, the Funk transform combines contributions from adjacent even harmonics in a single odd component of a transport field. We estimate the energy of each component both in a fixed direction and after summing over directions. For $n\ge475$ this gives an entropy contraction for arbitrary symmetric convex bodies. The contraction factor is at most $0.70\,(475/n)$, yielding a quantitative rate of convergence in affine entropy under iteration. For $3\le n\le474$ a signed cosine-transform inequality restricts the admissible section distributions. We verify a finite collection of scalar inequalities by computer using rational and interval arithmetic.
\end{abstract}
\maketitle

\section{Introduction}\label{intro}
Let $K$ be an origin-symmetric convex body in $\R^n$ with nonempty interior. Write $\kappa_j$ for the volume of the Euclidean unit ball in $\R^j$. The section of $K$ perpendicular to $u\in\sph$ determines the number
\begin{equation*}
 z_K(u)=\frac{\vol_{n-1}(K\cap u^\perp)}{\kappa_{n-1}} .
\end{equation*}
The eighth problem asks what happens when the same function prescribes the surface area measure $S_K$. Let $\sg$ denote the rotation-invariant probability measure on $\sph$ and consider
\begin{equation}\label{BP}
 \frac{\dif S_K}{n\kappa_n}=c\,z_K^{\,n+1}\dif\sg,\qquad c>0 .
\end{equation}
For the unit ball both densities are one. Applying an invertible linear map gives every centered ellipsoid, with a possible change of $c$. The converse is the eighth question in the 1956 list of
Busemann and Petty \cite{BP}, originally formulated in terms
of Gaussian curvature. As in \cite{ANRY,RTYZ}, we interpret
\eqref{BP} as an equality of measures, imposing no a priori
smoothness assumption on $\partial K$.

\begin{theorem}[Ellipsoid rigidity]\label{main}
Let $n\ge3$. An origin-symmetric convex body $K\subset\R^n$ satisfies \eqref{BP} for some $c>0$ if and only if $K$ is an ellipsoid.
\end{theorem}

Our starting point is that the two sides of \eqref{BP} have different effects on a single affine invariant. Write
\begin{equation}\label{defA}
 \vrel(D)=|D|/\kappa_n,\qquad C_D=(n+2)\Cov(\Unif D),\qquad
 \A(D)=\tfrac12\log\det C_D-\log\vrel(D).
\end{equation}
If $C_D=\Id$, then $\A(D)$ is the negative logarithm of the relative volume. The ball minimizes the integral of $|x|^2$ at fixed volume, with equality only for the ball centered at zero. Thus $\A(D)\ge0$, with equality precisely for centered ellipsoids. Here and throughout, bodies in statements involving $\A$ are origin-symmetric.

Let $IK$ have radial function $z_K$. This normalization of the intersection body differs from the customary one by a dimensional factor. Set
\begin{equation*}
                    a=\A(K),\qquad b=\A(IK).
\end{equation*}
The affine invariance of $\A$ allows us to choose a linear
position of $K$ suited to the surface area measure and then
change position to study $IK$ without altering either
entropy deficit $a$ or $b$.

The second theorem applies to arbitrary symmetric convex bodies, independently of the area equation. It quantifies the effect of a single application of $I$.
\begin{theorem}[Contraction in large dimension]\label{contraction}
Every origin-symmetric convex body in dimension $n\ge475$ satisfies
\begin{equation}\label{con}
             \A(IK)\le 0.70\,\frac{475}{n}\,\A(K).
\end{equation}
\end{theorem}
In particular, the affine entropy deficit decays
exponentially under iteration, with a contraction factor
of order $1/n$.

\subsection{Sections, curvature and iteration}
The first, fifth and eighth problems of Busemann and Petty
all involve the central section function
\begin{equation*}
    z_K=\Rad(\rho_K^{\,n-1})=\rho_{IK},
\end{equation*}
where $\Rad$ denotes the normalized Funk transform and
$\rho_K$ the radial function of $K$.
The same transform also underlies the study of iterated
intersection bodies. The first problem in
\cite{BP} asks whether an ordering of the central section
functions of two origin-symmetric convex bodies implies the same
ordering of their volumes. The answer is affirmative for $n\le4$
and negative for $n\ge5$. Gardner \cite{Ga3} established the
affirmative answer in dimension three, and Zhang \cite{Z4}
completed the solution by settling the four-dimensional case.
Gardner, Koldobsky and Schlumprecht \cite{GKS} gave a unified
analytic solution that explains the transition between dimensions
four and five.
The eighth problem instead prescribes the surface area measure
of the very body whose sections are taken.

Busemann's convexity theorem \cite{Bus49} allows iteration of $I$ in the class of origin-symmetric convex bodies. His intersection inequality \cite{Bus53} bounds the volume after one application. Lutwak's theory of intersection bodies and dual mixed volumes \cite{Lut88} places both the operator and integration against powers of the radial function in a common framework. We use two kinds of data from $IK$. Its radial moments give the covariance of a uniform point. Its $(n+1)$st radial power gives a measure against which we integrate support functions. Equation~\eqref{BP} turns this last integral into a mixed volume of $K$.

For comparison, the fifth problem asks for rigidity under $IK=cK^\circ$, or equivalently under constancy of $h_Kz_K$. Alfonseca, Nazarov, Ryabogin and Yaskin \cite{ANRY} proved local rigidity for the fifth and eighth problems in a Banach--Mazur neighborhood of the Euclidean ball. Their analysis identifies the special role of the quadratic harmonics. A linear image of the ball can already produce such a perturbation to first order. Recently, Ryabogin, Tatarko, Yaskin and Zvavitch \cite{RTYZ}
resolved the sixth and eighth problems in dimension three. Fish, Nazarov, Ryabogin and Zvavitch \cite{FNRZ} established local attraction for the iterates of the intersection body operator. Related uses of harmonic normalization for centroid operators occur in Reuter \cite{Reuter}. In our argument the centroid body occurs through a one-sided containment obtained from the projection of a section. The containment gives a pointwise test even when there is no proximity assumption.

Milman, Shabelman and Yehudayoff \cite{MSY} showed that the solutions of $I^2K=cK$ among star bodies in dimension at least three are centered ellipsoids. They interpret the second iterate variationally and use continuous symmetrization. The role of affine covariance in sharp integral-geometric inequalities is also explored in \cite{MY}. Integration of an arbitrary support function against \eqref{BP} brings in a mixed volume with $n-1$ arguments equal to $K$ and one free argument. Our comparison uses the freedom to insert a polar body in this second argument. Theorem~\ref{contraction} addresses a different aspect of iteration. It estimates a single step for arbitrary symmetric convex bodies in its dimensional range. 

\subsection{Why use an entropy deficit?}
The functional in \eqref{defA} has a direct probabilistic interpretation. If $U_D$ is uniform on $D$ and $G_D$ is the centered Gaussian of the same covariance, then
\begin{equation*}
 \A(D)=
 D_{\rm KL}(U_D\Vert G_D)
 - D_{\rm KL}(U_{\bk^n}\Vert G_{\bk^n}),
\end{equation*}
where $\bk^n$ is the unit ball and $D_{\rm KL}$ denotes relative entropy. This follows by integrating the Gaussian logarithm, a quadratic, against either law. Equivalently, for the isotropic constant in the convention
$L_D=(\det\Cov U_D)^{1/(2n)}|D|^{-1/n}$,
one has $\A(D)=n\log(L_D/L_{\bk^n})$. Thus the contraction concerns a ratio of isotropic constants with the ball as reference. The entropy interpretation of estimates on isotropic constants was emphasized by Bobkov and Madiman \cite{BM}. The slicing theorem of Klartag and Lehec \cite{KL} supplies the broader context for absolute estimates of these constants.

Two features of the deficit are useful here. First it is invariant under independent changes of linear position on the two sides. Second the same number is obtained as a Gaussian entropy deficit for a probability with potential $\|\cdot\|_D^2/2$, without subtracting a dimensional constant. Since the potential $V$ is homogeneous of degree two,
its Hessian is homogeneous of degree zero. Consequently,
$\log\det\nabla^2 V$ depends only on the angular variable
wherever it is defined. The inverse logarithmic Sobolev inequality of Artstein-Avidan, Klartag, Sch\"utt and Werner \cite{AKSW} and the functional inequalities in \cite{CF} motivate the use of this determinant. We need a quantitative comparison with the covariance deficit. In Proposition~\ref{trans} we derive the constants used here from a tested transport identity. The numerical constants enter the argument at different places. The absolute entropy estimate controls every projection in Section~\ref{matrix}, whereas the relative curvature estimate controls the logarithmic moment in Section~\ref{geo}.

\subsection{The angular variable}

To bound $b$ in terms of $a$, we seek to control the
deviation of the section function from its spherical mean.
Recall that
\begin{equation*}
 z_K=\rho_{IK}=\Rad(\rho_K^{\,n-1}),\qquad
 \Rad f(u)=\int_{\sph\cap u^\perp} f(v)\dd\sg_u(v),
\end{equation*}
where $\rho_K$ is the radial function and $\sg_u$ is
probability on the equator. Near the unit ball, a natural
approach is to start with an estimate on $\rho_K-1$.
However, even a small deviation from one can be greatly
amplified by taking the $(n-1)$st power.
We therefore work directly with the probability density
$f$ proportional to $\rho_K^{n-1}$. At a suitable position
it has zero second harmonic and relative entropy at most $a$.
The two properties hold at the same position.

The motivation for this normalization is already apparent
from the differential of $I$ at the ball. For a smooth even
perturbation $\rho=1+\varepsilon g$, the first variation of
the section function is $(n-1)\Rad g$. Its eigenvalues on
the constant and quadratic harmonics are $n-1$ and $-1$,
respectively. On the fourth harmonics the eigenvalue is
$3/(n+1)$, and the higher absolute eigenvalues decrease
by \eqref{funk}. Thus the constant and quadratic harmonics
are the only even modes that do not contract.
The normalization above fixes the constant component of $f$
and eliminates its quadratic component, leaving only strictly
contracting modes in $f-1$. We use the conventions for spherical transforms described in \cite{Groemer,GZ,Helgason,Koldobsky}.

\subsection{The comparison}

Our aim is to show that \eqref{BP} forces $a=0$,
which is equivalent to $K$ being an ellipsoid.
The central idea is to compare $a$ and $b$ in two
opposite directions. The geometric consequences of
\eqref{BP} yield a lower bound for $b$, while harmonic
analysis of the intersection body operator yields an
upper bound independent of \eqref{BP}. For $n\ge47$,
these bounds are incompatible whenever $a>0$ lies in
the admissible range. In lower dimensions, the section
estimates alone suffice to exclude nonellipsoidal solutions.

On the geometric side, denote the support function of a body by $h_D$. We minimize the functional
\begin{equation*}
 D\longmapsto
 \log\frac{\av{h_D\,\rho_L^{\,n+1}}^n}
 {\vrel(D)\vrel(L)^{\,n+1}}
\end{equation*}
for $L$ a dilate of $IK$. Here $\av{\cdot}$ is the integral against $\sg$. The minimizer is $K$ by \eqref{BP}. The test $D=L^\circ$ retains the volume of the polar, and a projection inequality bounds this volume from below. Both estimates contain the same scaling parameter. Using it twice is decisive in the intermediate range.

On the harmonic side, put $z=\Rad f$ and write a standard Gaussian vector as $G=r\theta$. The supporting plane to the square of the gauge of the body with radius $z$ leads to the field
\begin{equation*}
                     U=r\big((z-1)\theta-\gr z\big).
\end{equation*}
Let $\Pi_j$ be projection to the degree $j$ spherical harmonics, and let $\eta_j$ denote the multipliers of $\Rad$. For odd $j\ge3$ and any unit vector $e$ we have
\begin{equation}\label{preview}
 \Pi_j(U\cdot e)=rj\eta_{j-1}\Pi_j\big((e\cdot\theta)f\big).
\end{equation}
In fact the inputs of degrees $j-1$ and $j+1$ have the same coefficient in this expression. The sign change of the Funk multiplier is essential. The sum over $e$ in an orthonormal basis controls the entropy term. A separate bound uniform in $e$ pays for the change of covariance in the transport. In Section~\ref{field} the first quantity bounds a sum of errors, while the second bounds each coefficient inside a scalar maximization. These two operations lead to different dependence on the dimension.

\subsection{Proof strategy and dependencies}
Section~\ref{assembly} gives the short deduction of the rigidity theorem. A reader interested primarily in the contraction may proceed directly from Proposition~\ref{trans} to Section~\ref{position}. In the table, $a_*$ is the explicit entropy threshold in \eqref{astar} and \eqref{table}. The symbols (T), (Q) and (P) refer to Lemma~\ref{analytic}.
\begin{center}
\small
\begin{tabular}{@{}lll@{}}
\toprule
Dimension & Decisive comparison & Estimates\\
\midrule
$3$--$22$ & Signed cosine bound against a volume floor & (T)\\
$23$--$46$ & Section bound $a<a_*(0)=0$ under $a>0$ & (T), (Q)\\
$47$--$52$ & $b>3.37$ versus $b<3.20$ & (T), (Q), (P)\\
$53$--$474$ & Incompatible bounds on $b/a$ for $0<a<a_*$ & (T), (Q), (P)\\
$n\ge475$ & Contraction versus the area equation & (T), (Q), (P) at $j=3$\\
\bottomrule
\end{tabular}
\end{center}
For $47\le n\le474$, the section argument first forces $a<a_*$. The strict comparison of $b$ or $b/a$ is then made in a new linear position. No eigenbasis chosen for the section argument is carried over to the harmonic argument.

The accompanying code checks scalar inequalities after the analytic reductions. Appendix~\ref{verification} specifies the continuous intervals, the finite lists of witnesses and the enclosures used to verify them.

\begin{samepage}\begingroup\small\tableofcontents\endgroup\end{samepage}

\section{Analytic estimates and normalizations}\label{inputs}
Write $\ell(x)=x-1-\log x$ and $m(x)=x\log x-x+1$ for $x>0$. All logarithms are natural. The Euclidean norm of a tensor is its Hilbert--Schmidt norm. We write $\tf$ for orthogonal projection of a symmetric tensor onto the trace-free tensors of the same rank. A subscript $+$ on a scalar means positive part. In formulas involving a space of matrices, $|I\rangle\langle I|$ denotes the map $D\mapsto(\tr D)I$.

\subsection{Transport, quadratic forms and Appell tensors}
\begin{lemma}[Analytic estimates]\label{analytic}
The following estimates hold in every dimension.
\begin{enumerate}
\item[(T)] Let $\xi$ have even density proportional to $e^{-V}$ on $\R^d$, where $V\in C^\infty(\R^d)$ and $\alpha I\preceq\nabla^2 V\preceq\beta I$ for $0<\alpha<\beta<\infty$. For the Brenier map $T$ from the standard Gaussian to $\xi$, the derivative $\tau=DT$ satisfies $\E|\nabla\tau|^2<\infty$ and the tested identity \eqref{tested} for every $C^1$ function on a neighborhood of $[\beta^{-1/2},\alpha^{-1/2}]$.
\item[(Q)] For every centered log-concave random vector $Y$ with covariance $S$ and every symmetric matrix $D$,
\begin{equation}\label{qv}
                 \Var(Y^\T D Y)\le8\tr(SDSD).
\end{equation}
\item[(P)] For an isotropic log-concave vector $X$, define symmetric Appell tensors by the expansion at zero
\begin{equation*}
  \frac{\exp(t\cdot X)}{\E\exp(t\cdot X)}
  =\sum_{j\ge0}\frac{1}{j!}\,\ip{\mathcal P_j(X)}{t^{\otimes j}}.
\end{equation*}
For $3\le j\le5$ and every unit symmetric tensor $D$ of rank $j$,
\begin{equation}\label{appeq}
  \|\ip{\mathcal P_j(X)}D\|_2\le L_j,\qquad
  L_j=33\,\frac{j!}{6}\,22.3^{(j-3)/2}.
\end{equation}
\end{enumerate}
\end{lemma}
\begin{proof}
For (T), Kipp and Milman \cite[(2.1)--(2.2), Lemma 2.2 and Appendix A.1]{KM} give the spectral bounds, the matrix identity and the square integrability of $\nabla\tau$. We derive \eqref{tested} from these facts at the start of Appendix~\ref{transportproof}.

For (Q), the case $S=0$ is immediate. Otherwise $Y$ lies almost surely in the range of $S$. Compress $D$ to that subspace, set $Z=S^{-1/2}Y$ there and put $M=S^{1/2}DS^{1/2}$. Since $Z$ is isotropic and log-concave, Letwin \cite[Theorem 1.2]{Letwin} gives
\begin{equation*}
 \Var(Y^\T D Y)=\Var(Z^\T MZ)
 \le 2\E|2MZ|^2=8\tr(M^2)=8\tr(SDSD).
\end{equation*}
The estimate holds for every symmetric $M$, including indefinite and singular matrices. The improvement for the scalar part in \eqref{vargrp} will come from replacing the radial distribution.

For (P), the generating function and the ordered Hilbert--Schmidt norm agree with those in \cite[Sections 2.1.1--2.1.2]{BK}. The map $g\mapsto\E[g\mathcal P_j(X)]/j!$ and its adjoint $D\mapsto\ip{\mathcal P_j(X)}D/j!$ have the same norm. By equations (2.5)--(2.6) and Theorem 3.2 of Balasubramanian and Kasiviswanathan \cite{BK},
\begin{equation*}
 \frac1{j!}\sup_{\|D\|_{\HS}=1}\|\ip{\mathcal P_j(X)}D\|_2
 \le \frac{11}{2}\left(\frac{223}{10}\right)^{(j-3)/2}
 \qquad (j\ge3),
\end{equation*}
where the supremum is over symmetric tensors. Multiplication by $j!$ gives \eqref{appeq}. The class of measures in \cite{BK} allows the potential to take the value $+\infty$, so this estimate includes isotropic uniform laws on convex bodies.
\end{proof}

All matrix norms inside expectations are Hilbert--Schmidt norms unless the operator norm is indicated. The position used in Proposition~\ref{trans}(iii) is obtained by varying the target of the transport. It need not coincide with the covariance position used for the geometric equation. In the sequel $A_j$ denotes an upper bound for an ordinary angular moment.

\subsection{The area measure and linear changes of variables}

We use the classical Minkowski first inequality, the Cauchy projection formula, the Blaschke--Santal\'o inequality, Busemann's convexity theorem for intersection bodies and the Busemann intersection inequality \cite{Gardner,Schneider,MSY,LZ}. In our normalization the last inequality reads
\begin{equation}\label{buse}
                     \vrel(IK)\le \vrel(K)^{n-1}.
\end{equation}
These facts have different uses. Busemann's theorem gives convexity of the body with gauge used in Section~\ref{field}. Inequality \eqref{buse} is used for the upper bound on $Z$ in \eqref{Zbounds}. For the normalization in \eqref{buse}, the Euclidean ball has section function identically one.

Here is the covariance calculation for the equation. Given $P\in {\rm GL}(n)$, write $d=|\det P|$, $t=|P^\T u|$ and $v=P^\T u/t$. The Jacobian of $P$ on $v^\perp$ equals $d/t$. Consequently
\begin{equation*}
 z_{PK}(u)=(d/t)z_K(v),\qquad I(PK)=dP^{-\T}IK .
\end{equation*}
The spherical change of direction $u\mapsto v$ has Jacobian $d/t^n$, by computing the volume of narrow cones. A boundary element with outer normal $v$ acquires the factor $d/t$. Thus a density $F_K=\dif S_K/(n\kappa_n\dif\sg)$ satisfies
\begin{equation*}
 F_{PK}(u)=\frac{d^2}{t^{n+1}}F_K(v).
\end{equation*}
These surface Jacobians hold almost everywhere on convex boundaries, or follow by approximation and weak convergence of area measures \cite{Schneider}. Hence the constant in \eqref{BP} changes by $d^{1-n}$, and both $a$ and $b$ are unchanged. See also \cite{ANRY} for this covariance in the characterization problem.

To justify working with curvature, $\rho_K$ is positive and Lipschitz. Rotating the equator gives the same properties for $z_K$. The positive H\"older density in \eqref{BP} has zero first moment. Minkowski regularity \cite[Theorem 9.2.6]{BFR} gives a $C^{2,\alpha}$ support function with positive curvature radii, for $0<\alpha<1$.

\subsection{Two affine functionals}
For a probability law $\xi$ on $\R^d$ let $h(\xi)$ be its differential entropy, $h_G=d\log(2\pi\en)/2$, and put
\begin{align}
 \Ax(\xi)&=h_G+\tfrac12\log\det\Cov\xi-h(\xi),\label{defax}\\
 \Jx(\xi)&=2h_G-2h(\xi)-\E_\xi\log\det\nabla^2 V,\qquad \xi\propto e^{-V}.\label{defjx}
\end{align}
Both quantities are invariant under invertible linear maps. We will use $\Jx$ only for potentials with positive definite Hessian almost everywhere and the uniform bounds specified below. We record here the three consequences of (T) that are used in the proof.

\begin{proposition}\label{trans}
Let $\xi$ be an even log-concave law with full-dimensional density.
\begin{enumerate}
\item $\Ax(\xi)\le .18933d$. In particular every isotropic projection in dimension $k$ has entropy at least $1.2296k$.
\item For the smooth uniformly convex potentials of (T) one has $\Jx(\xi)\ge5\Ax(\xi)$. The same holds for the squared gauges divided by two of $C^{2,\alpha}$ bodies of positive curvature.
\item In a linear position in which $\E\tau=I$ for the transport from the standard Gaussian to a smooth law as in (T),
\begin{equation}\label{lineartau}
       \Vv:=\E\|\tau-I\|_{\HS}^2
          \le3.2\,\Dd,\qquad \Dd:=\E\tr\ell(\tau)=h_G-h(\xi).
\end{equation}
Such a position exists.
\end{enumerate}
\end{proposition}
The proof is in Appendix~\ref{transportproof}. To transfer these bounds to convex bodies, use \eqref{defA} with $n=d$, write $\rho=\rho_D$ and let $\pi_D$ be cone probability, the image under radial projection of the uniform probability on $D$. Its density in direction $\theta$ is $\rho(\theta)^d/\vrel(D)$. For a point $Y=R\rho(\theta)\theta$ with direction $\pi_D$ and independent gauge $R$, the uniform law corresponds to $\Prob(R\le s)=s^d$ for $0\le s\le1$. The probability with density proportional to $\exp(-\|x\|_D^2/2)$ corresponds to the $\chi_d$ law. The two second moments of $R$ are $d/(d+2)$ and $d$. Therefore
\begin{equation}\label{coneC}
 C_D=d\E_{\pi_D}[\rho^2\theta\theta^\T]
    =\Cov\!\left((2\pi)^{-d/2}\vrel(D)^{-1}
                 e^{-\|\cdot\|_D^2/2}\dif x\right).
\end{equation}
The second law has entropy $h_G+\log\vrel(D)$ and its affine deficit is exactly $\A(D)$. The uniform law has entropy $\log|D|$ and its deficit exceeds $\A(D)$ by the deficit of the uniform ball. Applying Proposition~\ref{trans}(i) to the second law and then to the uniform law gives, with a slight relaxation of the numerical constant,

\begin{equation}\label{amax}
 a\le .18934 n,\qquad
 \exp(-\A(D))\ge A_{\min}(n):=
 \frac{\exp(n[\log(2\pi\en)/2-.18934])}{(n+2)^{n/2}\kappa_n}
\end{equation}
for $D\subset\R^n$.

\section{What the area equation forces}\label{geo}
In this section assume \eqref{BP}, put $C_K=I$ and set
\begin{equation}\label{scales}
 L=e^a IK,\quad s=\rho_L,\quad Z=\av{s^n},\quad w=Z^{-1},\quad
 B=C_L,\;  T=B^{-1/2}L,\;  r=\rho_T,\;  A=e^{-b}.
\end{equation}
Here $\vrel(T)=A$ and $\det B=(Aw)^{-2}$. Under cone probability on $K$, the mean of $\rho_K^2$ is one. In particular $\av s=\E_{\rm cone}\rho_K^{-1}\ge1$. By \eqref{buse},
\begin{equation}\label{Zbounds}                 1\le Z\le e^a. \end{equation}
Let $M=n\kappa_n/(2\kappa_{n-1})$. Introduce three parameters
\begin{equation*}
 \lambda=ce^{-na},\qquad \gamma=\lambda Z,\qquad
 \delta=\gamma Z^{1/n}.
\end{equation*}
Thus $\dif S_K/(n\kappa_n)=e^{-a}\lambda s^{n+1}\dif\sg$. The cone probability written in normal coordinates is $\dif\nu=\lambda h_Ks^{n+1}\dif\sg$.

\subsection{A mixed volume minimum}
For a symmetric convex body $D$ put $p(D)=-\log(\vrel(D)\vrel(D^\circ))$. Recall the normalized cosine transform and centroid body
\begin{equation*}
 \Cos f(e)=M\int_{\sph}|e\cdot v|f(v)\dd\sg(v),\qquad
 h_{\Gamma L}=\Cos(s^{n+1})/Z .
\end{equation*}
The support function is $(n+1)M/n$ times the absolute first moment of the corresponding linear functional on a uniform point of $L$. Thus $\Gamma$ commutes with linear maps.

The centroid construction goes back to Petty \cite{Petty}. For background on its volume inequalities see \cite{CG,LYZ}. Our use of the construction is pointwise. The factor in its definition is fixed by $\Cos 1=1$ and hence $\Gamma\bk^n=\bk^n$.

\begin{lemma}\label{geomlemma}
We have $T\subseteq\gamma\Gamma T$ and
\begin{equation}\label{min}
 p(K)\le a-n\log\delta
 =\inf_D\log\frac{\av{h_Ds^{n+1}}^n}{\vrel(D)Z^{n+1}}
 \le p(T)\le b+n\log\gamma ,
\end{equation}
where the infimum is over symmetric convex bodies with interior.
\end{lemma}
\begin{proof}
Project $K\cap v^\perp$ onto $e^\perp$. Its projected volume is $|e\cdot v|\kappa_{n-1}z_K(v)$. Taking the supremum in $v$ and applying the Cauchy projection formula gives
\begin{equation*}
 h_L(e)\le \frac{e^a}{\kappa_{n-1}}|\proj_{e^\perp} K|
 =\gamma h_{\Gamma L}(e).
\end{equation*}
Apply $B^{-1/2}$. Since $\av{r^{n+2}}=\av{r^n}=A$, Cauchy--Schwarz gives $\av{h_T}\le\gamma\av{r^{n+1}}/A\le\gamma$. Consequently
$\vrel(T^\circ)=\av{h_T^{-n}}\ge\gamma^{-n}$.

The mixed volume $V_1(K,D)/\kappa_n=e^{-a}\lambda\av{h_Ds^{n+1}}$ is at least $e^{-(n-1)a/n}\vrel(D)^{1/n}$ by Minkowski's first inequality. Equality holds at $K$. Substituting the value at $K$ gives the stated minimum. H\"older's inequality in the form
$Z^{n+1}\le\av{h_Ds^{n+1}}^n\vrel(D^\circ)$
gives its lower bound. For the upper bound take $D=L^\circ$, whose support function is $1/s$. The test has value $p(L)=p(T)$. To check the directions of the inequalities explicitly, set $D=K$ in the H\"older bound, since the minimum is attained there. For the upper test the numerator is $Z^n$ and the denominator is $\vrel(L^\circ)Z^{n+1}$. The last bound in \eqref{min} now follows from $\vrel(T^\circ)\ge\gamma^{-n}$.
\end{proof}

\subsection{A logarithmic moment}
Set $V=\vrel(K^\circ)$ and $x=Z^{1/n}/(h_Ks)$. The double cone spanned by a central section and opposite support points is contained in $K$. It follows that $h_Ks\le M$. Integration against $\nu$ yields
\begin{equation}\label{logmoment}
 x\ge M^{-1},\qquad \E_\nu x=\delta,\qquad
 \E_\nu x^{n+1}=\delta V,\qquad V\le e^a .
\end{equation}
We give the local determinant calculation, as it connects a normal coordinate on the original body to a radial coordinate on its intersection body. For $y\in\partial K$ let $u$ be the outer normal and $h=y\cdot u$. Set $\Phi(y)=\|y\|_K^2/2$ and denote the principal curvatures at $y$ by $\kappa'_1,\ldots,\kappa'_{n-1}$. Euler's identity and the fact that $\Phi$ is constant on the boundary give
\begin{equation*}
 \nabla\Phi(y)=u/h,\qquad \nabla^2\Phi(y)y=u/h.
\end{equation*}
For a unit principal direction $e_i$ differentiate $\Phi$ twice along a boundary curve tangent to $e_i$. Its normal acceleration is $-\kappa'_i$, so the tangential Hessian is diagonal with entries $\kappa'_i/h$. In the basis $(e_1,\ldots,e_{n-1},y)$ the mixed entries with $y$ vanish and the last diagonal entry is one. The basis matrix has determinant of absolute value $h$. Dividing the determinant of the bilinear form in that basis by $h^2$ gives
\begin{equation*}
 \det\nabla^2\Phi(y)=\frac{\prod_i\kappa'_i}{h^{n+1}}
             =\frac{1}{c\,z_K(u)^{n+1}h^{n+1}}.
\end{equation*}
The Hessian is homogeneous of degree zero. Its logarithmic determinant can therefore be averaged under the gauge law using cone probability alone. In normal coordinates this probability is $h_K\dif S_K/(n|K|)=\dif\nu$. Since $z_K=e^{-a}s$ and $\delta=ce^{-na} Z^{(n+1)/n}$,
\begin{align*}
 \Jx&=2a+\log c+(n+1)\E_\nu\log(h_Kz_K)\\
     &=a+\log\delta-(n+1)\E_\nu\log x .
\end{align*}
Proposition~\ref{trans}(ii) applied to this law yields

\begin{equation}\label{Jx}
           5a\le a+\log\delta-(n+1)\E_\nu\log x .
\end{equation}

For $0<q<1$ let $g(q)=(1+1/n)\ell(q)/m(q)$ and $g_n=g(1/M)$. On $[q,\infty)$,
\begin{equation}\label{logcomp}
              (n+1)\ell(x)\le ng(q)m(x).
\end{equation}
Both functions vanish to second order at one and the ratio of second derivatives is $1/x$. Monotonicity of the quotient follows by two integrations, or by the monotone form of l'H\^opital's rule on either side of one.

\begin{proposition}\label{lower}
Suppose $a>0$. If $g_n<4$, then
\begin{align}
 \delta&\le1-\frac{(4-g_n)a}{n(1+g_n)-g_n a}<1,\label{bounddelta}\\
 -\log\gamma&\ge\frac{5\log Z}{n(1+g_n)},\qquad
 b\ge\left(\frac{10}{1+g_n}-1\right)a .\label{boost}
\end{align}
For every $n\ge475$, with $s_0=n/475$, one also has
\begin{equation}\label{largelower}
                 b\ge\frac{5a}{4.1+.58\log s_0}.
\end{equation}
\end{proposition}
\begin{proof}
Under $x\dif\nu/\delta$ the mean of $x^n$ is $V$. Jensen therefore gives $n\E_\nu x\log x\le\delta\log V\le\delta a$. In particular $\E_\nu m(x)\le\delta a/n+1-\delta$. Upon writing $-\log x=1-x+\ell(x)$, equations \eqref{logcomp} and \eqref{Jx} give
\begin{equation*}
 4a\le \log\delta+(n+1)(1-\delta)
          +ng_n(\delta a/n+1-\delta).
\end{equation*}
Use $\log\delta\le\delta-1$ and isolate the coefficient of $1-\delta$ to get
\begin{equation*}
 (4-g_n)a\le (1-\delta)[n(1+g_n)-g_n a].
\end{equation*}
The bracket is positive by \eqref{amax}. Now $-\log\gamma=-\log\delta+(\log Z)/n$, so \eqref{Zbounds} gives the first bound in \eqref{boost}. The second follows from
\begin{equation}\label{double}
             b\ge a-2n\log\delta+\log Z
\end{equation}
by Lemma~\ref{geomlemma}. Indeed the upper and lower bounds on $p(T)$ give $b\ge a-n\log\delta-n\log\gamma$, and $\gamma=\delta Z^{-1/n}$. Since $-\log\delta\ge (4-g_n)a/[n(1+g_n)]$ and $\log Z\ge0$, the coefficient of $a$ is at least $1+2(4-g_n)/(1+g_n)=10/(1+g_n)-1$. The two occurrences of $\log\delta$ have distinct origins, one in the mixed volume and one in the polar volume.

For large $n$ put $y=x/V^{1/n}$ and $d=\delta/V^{1/n}$. Then $\E_\nu y=\E_\nu y^{n+1}=d\le1$, and $\E_\nu y\log y\le0$. Write $p=p(K)$. The minimum in \eqref{min} equals $p-n\log d$ and is at most $b$. To see the latter statement directly, the minimum is invariant under a linear map $L\mapsto PL$ by changing the test body to $P^\T D$ in the volume integral over $L$. More explicitly,
\begin{equation*}
 \av{h_D\rho_L^{n+1}}=\frac{n+1}{n\kappa_n}\int_L h_D(x)\dd x
\end{equation*}
for the degree-one homogeneous extension of $h_D$. The numerator inside the logarithm acquires $|\det P|^n$ and the test body changes to $P^\T D$. The transformed denominator has exactly the same scaling after this change of test. Now send $L$ to $T$ and test with the ball. The quotient is at most $A^n/A^{n+1}=e^b$ since $\av{r^{n+1}}\le A$. This argument also works when $\gamma>1$.
By \eqref{amax} and $M\le\sqrt{\pi n/2}$, where the last bound follows by log-convexity of the gamma function,
\begin{equation*}
 y\ge q=.78/\sqrt{\pi n/2}.
\end{equation*}
By \eqref{Jx} and \eqref{logcomp},
\begin{equation*}
 5a\le p+\log d-(n+1)\E_\nu\log y
 \le p+n(1+g(q))(1-d)\le (1+g(q))b.
\end{equation*}
Here $p\ge0$ by Blaschke--Santal\'o. The denominator $m(q)$ increases with $n$ and $\ell(q)\le\ell(q|_{n=475})+\frac12\log s_0$. The two endpoint comparisons of Appendix~\ref{verification} give $g(q)\le3.1+.58\log s_0$.
\end{proof}

\section{Reduction of the rigidity theorem}\label{assembly}
We separate the estimates needed for the proof so that the roles of the equation, the unrestricted harmonic bounds and the finite verification are explicit. For $3\le n\le474$ the checks below give $g_n<4$. Write
\begin{equation}\label{astar}
 a_*(d)=\frac{n(1+g_n)d}{4-g_n+g_nd},\qquad
       L_n^{\rm ent}=\frac{10}{1+g_n}-1 .
\end{equation}
The implication $a\ge a_*(d)\Rightarrow \delta\le1-d$ is immediate from \eqref{bounddelta}. The following table specifies a number $d_n$ in each finite range where it is used.
\begin{equation}\label{table}
\begin{array}{c|rrrrrrr}
 n&23\text{--}46&47&48\text{--}50&51&52\text{--}54&55\text{--}57&58\text{--}98\\
 \hline
 d_n&0&.0098&.0115&.0135&.0155&.019&.026
\end{array}
\end{equation}
For $99\le n\le474$ put $d_n=.027$.

\begin{proposition}[Section estimates]\label{sectionest}
For a solution of \eqref{BP} with $a>0$ the following conclusions hold.
\begin{enumerate}
\item Such a solution is impossible in dimensions $3\le n\le22$.
\item If $23\le n\le474$, then $a<a_*(d_n)$.
\item If $47\le n\le52$, then $b>3.37$.
\end{enumerate}
\end{proposition}
\begin{proposition}[Harmonic estimates]\label{harmest}
Let $47\le n\le474$ and let $K$ be any symmetric convex body with $0<a\le a_*(d_n)$. Then
\begin{align*}
 b&<3.20 &&(47\le n\le52),\\
 b&<(L_n^{\rm ent}-.12)a &&(53\le n\le474).
\end{align*}
\end{proposition}
The first proposition is proved in Sections~\ref{cosine}--\ref{matrix}. The second is proved in Sections~\ref{position}--\ref{finitehigh}. It makes no use of the area equation.

\begin{proof}[Proof of Theorem~\ref{main} given the estimates]
A nonellipsoidal solution has $a>0$. Proposition~\ref{sectionest} excludes dimensions through $46$, since $a_*(0)=0$. In dimensions $47$ through $52$ the absolute bounds on $b$ contradict each other. In dimensions $53$ through $474$ apply Proposition~\ref{harmest} and \eqref{boost}. Finally, for $s_0\ge1$, $.70(4.1+.58\log s_0)<5s_0$. Thus Theorem~\ref{contraction} contradicts \eqref{largelower}. Conversely the ball solves \eqref{BP}, and linear invariance proves the assertion for ellipsoids.
\end{proof}

\section{A signed cosine-transform estimate}\label{cosine}
Continue to use the position $C_K=I$ of Section~\ref{geo}, with $a>0$, $n\le474$. We then have $\gamma<1$ and $A<1$, since $A=1$ would give $T$ a ball, contradicting $T\subseteq\gamma\Gamma T$.

\subsection{Elementary bounds for the two radii}
For a unit vector $e$, the density on $[0,\infty)$ of the absolute projection of a uniform point of a symmetric convex body is nonincreasing. Its $(n-1)$st root is concave on its support, by Brunn--Minkowski. Such a density is a mixture of uniform densities on intervals with left endpoint zero. Its mean is at most $\sqrt{3}/2$ times its root mean square, by Cauchy--Schwarz on the mixing law. Applied to $T$ this gives
\begin{equation}\label{radiusbound}
 r\le\gamma R_n,\qquad R_n=\frac{\sqrt{3}}2\,\frac{M(n+1)}{n\sqrt{n+2}}.
\end{equation}

For $K$, this density has value $p_0=ns(e)/M$ at zero. Compare it to $p_0(1-p_0 t/n)_+^{n-1}$. On the common support the difference of the roots is concave and vanishes at zero. If the original support were longer it would dominate the comparator on its entire support, contradicting equality of masses. Otherwise the difference changes sign at most once, from positive to negative. The original second moment is therefore no larger than that of the comparator. Consequently
\begin{equation*}
 \frac1{n+2}\le\frac{2(n/p_0)^2}{(n+1)(n+2)},\qquad
 s\le u_n=M\sqrt{2/(n+1)}.
\end{equation*}
Define $d_j(x)=x^j-1-j(x-1)$ in this section and set
\begin{equation}\label{traceB}
 \mathcal B_n=\frac{u_n^n(u_n^2-1)-2(u_n-1)}{u_n^n-1-n(u_n-1)} .
\end{equation}
The quotient $d_{n+2}/d_n$ is increasing on $[0,\infty)$ by comparison of second derivatives. Hence $d_{n+2}(s)-d_n(s)\le\mathcal B_n d_n(s)$. Integrate and use $\av s\ge1$ and $n\mathcal B_n>2$ to obtain
\begin{equation}\label{traceZ}
 \tr B/n\le1+\mathcal B_n(1-w),\qquad
 b\le(n\mathcal B_n/2-1)\log Z .
\end{equation}
Indeed $(2/n)(b+\log Z)=(\log\det B)/n\le\log(\tr B/n)\le\mathcal B_n(1-1/Z)\le\mathcal B_n\log Z$. In particular $\gamma\le A^\zeta$ for either of the two choices
\begin{equation}\label{zeta}
 \zeta=\frac1{n(n\mathcal B_n/2-1)}
 \quad\text{or}\quad
 \zeta=\frac5{n(1+g_n)(n\mathcal B_n/2-1)} .
\end{equation}
These follow from $\delta<1$ and \eqref{boost}, respectively.

\subsection{Retaining the sign}
Use the cone measure $\dif\pi=r^n\dif\sg/A$ on $T$ and put $Y=r^{n+2},\,D=r^{n+1},\,U=r^n$. Then $\av Y=\av U=A$, $\av D\le A$ and $\Pi_2Y=0$. The even multipliers of $\Cos$ satisfy
\begin{equation*}
 c_0=1,\qquad c_{j+2}=-\frac{j-1}{n+j+1}c_j .
\end{equation*}
This follows by the Funk--Hecke formula, or from $(\lap+n-1)\Cos=(n-1)\Rad$ and the multipliers in \eqref{funk}. Put
\begin{equation*}
              c_-=\frac1{(n+1)(n+3)},\qquad c_+=\frac{3c_-}{n+5}.
\end{equation*}
After the constant and quadratic spaces the most negative and most positive multipliers are $-c_-$ and $c_+$.

\begin{lemma}\label{signed}
Suppose $\gamma\le k\le1$. For every $l>0$,
\begin{align}
 4A\big[\av{Yr}/k-\av D\big]
 &\le \frac{c_-}l\av{(Y-lD)^2}+\frac{c_+}l\Var_\sg(Y+lD),\label{signed1}\\
 \E_\pi P_{k,A}(r)&\le0,\label{signed2}\\
 P_{k,A}(r)&=\frac{r^3}k-r-\frac{r^{n+2}}{4Al}
      \big[c_-(r-l)^2+c_+(r+l)^2\big].\nonumber
\end{align}
\end{lemma}
\begin{proof}
Multiply $r/k\le h_{\Gamma T}=\Cos D/A$ by $Y$ and integrate. The constant contribution to $\av{Y\Cos D}$ is $A\av D$. In the negative and positive eigenspaces use $4(\pm\ip{Y_j}{D_j})\le\|Y_j\pm lD_j\|_2^2/l$ with the applicable sign. Enlarge each sum of squares to all nonconstant modes, restoring the constant only in the negative group. This proves \eqref{signed1}. Restore the other constant and divide by $4A^2$ for \eqref{signed2}.
\end{proof}

\begin{lemma}[First exclusion]\label{first}
For $0<A_0<1$ and one of the choices in \eqref{zeta}, let
\begin{equation*}
 F_n(t)=\frac14\left[\frac{c_-t^{n+2}}{t+1}
    +c_+\left((t+1)\sum_{i=0}^n(n+1-i)t^i+n+2+\frac1{t+1}\right)\right].
\end{equation*}
If
\begin{equation}\label{testfirst}
 (n+2)\zeta<1,\qquad
 \frac{-\zeta A_0\log A_0}{1-A_0}>c_+,\qquad
 F_n(R_n A_0^\zeta)<A_0 ,
\end{equation}
then $A<A_0$.
\end{lemma}
\begin{proof}
Suppose $A\ge A_0$. Apply \eqref{signed1} with $l=1$ and $k=\gamma$. The identity
$\av{Yr-D}=\av{U(r+1)(r-1)^2}$ follows by subtracting $\av{Y-U}=0$. Also $\av{Yr}\ge A$ by Jensen. Put $W=U+n(U-Y)/2$. Then
\begin{equation*}
 \Var_\sg(Y+D)\le\av{(Y+D-2)^2}-4(1-A)^2
 =\av{(Y+D-2)^2-4(1-W)}+4A(1-A).
\end{equation*}
The last summand multiplied by $c_+$ is strictly smaller than $4A^2(\gamma^{-1}-1)$, by \eqref{testfirst} and monotonicity of $-A\log A/(1-A)$. The two remaining integrands on the right of \eqref{signed1}, including their coefficients, add to $4U(r+1)(r-1)^2 F_n(r)$ by expansion. We used $d_{n+2}(r)/(r-1)^2=\sum_{i=0}^n(n+1-i)r^i$.
The function $F_n$ is increasing and $tF_n'(t)\le(n+2)F_n(t)$, termwise for the latter assertion. Thus $F_n(R_n A^\zeta)/A$ decreases with $A$. By \eqref{radiusbound}, $F_n(r)<A$, which contradicts the strict comparison.
\end{proof}

The verification of \eqref{testfirst} uses the following three rows. The first gives Proposition~\ref{sectionest}(i) by \eqref{amax}. The other rows initiate the comparisons in Section~\ref{matrix}.
\begin{center}
\begin{tabular}{ccc}\toprule
Dimension&Choice in \eqref{zeta}&$A_0$\\\midrule
$3$--$22$&first&$A_{\min}(n)$\\
$23$--$46$&second&$e^{-2.51}$\\
$47$--$52$&second&$e^{-2.30}$\\\bottomrule
\end{tabular}
\end{center}
For example, in dimension $22$ the last comparison is between $0.04963582$ and $0.04992940$ to eight decimal places.

\section{A fourth moment constraint}\label{fourth}
We now exploit the fact that a direction in which the centroid body has large support cannot also have an arbitrarily large fourth moment. This couples the pointwise envelope for $r$ with an integral constraint.

Let $U$ be uniform on $T$, put $X_v=\sqrt{n+2}|v\cdot U|$, and write
\begin{equation*}
 H_v=\frac{n+4}{3(n+2)}\E X_v^4,\quad
 L_n=\frac{(n+1)M}{n\sqrt{n+2}},\qquad y=r(v)^2.
\end{equation*}
Then $\E X_v^2=1$ and $r(v)\le k L_n\E X_v$ if $\gamma\le k$.
For $0\le z\le1$, consider the density equal to one on $[0,1-z]$ and equal to $(1-(t-1+z)/(nz))_+^{n-1}$ thereafter, interpreted as a uniform density for $z=0$. Integration gives the moments
\begin{equation*}
 p_j(z)=\frac{(1-z)^{j+1}}{j+1}
   +\sum_{i=0}^j\frac{j!\,n!\,n^i}{(j-i)!(n+i)!}(1-z)^{j-i}z^{i+1}.
\end{equation*}
\begin{lemma}\label{plateau}
For each $v$ there exists a common $z\in[0,1]$ such that
\begin{equation*}
 y\le k^2 X(z),\qquad H_v\le H(z),\quad
 X=L_n^2p_1^2/p_2,\qquad H=(n+4)p_4/[3(n+2)p_2^2].
\end{equation*}
Moreover
\begin{equation}\label{fourint}
                \E_\pi[y^2(2-H_v)-1]\le0,\qquad \E_\pi y=1 .
\end{equation}
\end{lemma}
\begin{proof}
Write $g_z$ for the comparison density rescaled to second moment one and $p$ for the density of $X_v$. The mean for $g_0$ is an upper bound by the uniform mixture argument. The cone comparison of Section~\ref{cosine} gives $p(0)\le g_1(0)$. On their common support the positive set of $p-g_1$ is an interval by concavity of the root. If $p$ extends beyond $g_1$, the difference can change sign at most once, which is impossible for distinct densities with the same second moment. Thus the signs, in order, are $-,+,-$ unless the densities coincide. Integrating against the monic quadratic with roots at the sign changes shows that the mean of $p$ is at least that of $g_1$.

Match the mean by continuity in $z$. On the plateau $p-g_z$ is decreasing, and on the sloping part its positive set is an interval. If the support of $p$ extends farther, the final sign on the sloping part is positive. The three matching moments of orders zero through two force at least three sign changes for a nonzero difference, by testing with a polynomial having roots at the changes. Hence the only possible signs are $+,-,+,-$. Call the changes $a_1,a_2,a_3$. The product
\begin{equation*}
 (p(t)-g_z(t))(t+a_1+a_2+a_3)\prod_{i=1}^3(t-a_i)
\end{equation*}
is nonpositive. The cubic coefficient vanishes, so integration proves the fourth moment comparison.

Finally $H_v$ is the integral of $n(n+2)(v\cdot u)^4/3$ against $r(u)^{n+4}\dif\sg(u)/A$. This kernel is positive semidefinite by the fourth tensor power and has constant multiplier one. Testing on the same density gives $\E_\pi y^2 H_v\ge(\E_\pi y^2)^2$. This implies \eqref{fourint}, since $2t-t^2\le1$. The mean follows from $C_T=I$.
\end{proof}

Replace $M$ in $X$ by an upper rational approximation and denote the resulting function by $\widehat X$. For $23\le n\le98$ put $k=.974$, and for $99\le n\le474$ put $k=.973$. The following scalar inequalities on $[0,1]$ are verified in Appendix~\ref{verification}, with $Y=k^2\widehat X$.
\begin{equation}\label{floor}
 \widehat X'\le0,\quad H'\ge0,\quad H\le2,\quad Y\le1.2,\quad
 Y^2(2-H)-1-5.9(Y-1)\ge10^{-7}.
\end{equation}
If $\gamma\le k$, the last expression can only increase upon replacing $Y$ by $y$ and $H$ by $H_v$, since $4Y<5.9$. Integration contradicts \eqref{fourint}. Thus $\gamma>k$. Since $\delta\ge\gamma$, this proves Proposition~\ref{sectionest}(ii) for $58\le n\le474$.

In the remaining dimensions set $l=1.04$ in \eqref{signed2}. Given $\gamma\le k$, a sufficient condition for $A<\beta$ is the existence of $t\in\R$, $\mu\ge0$ such that
\begin{equation}\label{pair}
 P_{k,\beta}(r)+t(1-r^2)+\mu[r^4(2-H_v)-1]>0
\end{equation}
in every direction. Indeed $P_{k,A}$ increases with $A$, so \eqref{signed2} and \eqref{fourint} exclude $A\ge\beta$. If $r^2\le k^2\widehat X(1)$ use $H_v\le2$. Otherwise choose $z'$ with $r^2=k^2\widehat X(z')$. We may take $z'\ge z$ in Lemma~\ref{plateau} and use $H_v\le H(z')$. This reduces \eqref{pair} to two one-variable tests.

\section{Distribution of the sections and a determinant bound}\label{matrix}
The estimate $A<\beta$ describes $L$ after it has been put in covariance position. We need a comparison with its volume before this change of position. A decomposition according to the size of $s$ permits a simultaneous test of many eigenspaces.

\subsection{A weighted group of directions}
The map $s(v)v\mapsto r(\theta)\theta=B^{-1/2}s(v)v$ sends $ws^n\dif\sg$ to $\pi$ by invariance of cone probability. Set
\begin{equation*}
 T_n(s)=1+n(s-1),\quad c_*=1.16,\quad
 \omega=\begin{cases}1&s\le c_*,\\T_n(s)/s^n&s>c_*,\end{cases}
 \qquad G=n\E_\pi[\omega r^2\theta\theta^\T].
\end{equation*}
Let $q=\E_\pi\omega$, let $x_i$ be the eigenvalues of $G$ and denote index averages by a bar, so that $m=\bar x$. Since $\omega s^n\ge T_n(s)$ and $C_T=I$,
\begin{equation}\label{grp}
 q\ge w,\qquad 0\preceq G\preceq I,\qquad m\ge1-R_*^2(1-q)
 \quad(R_*\ge kR_n,\ \gamma\le k).
\end{equation}
Write $\tau=1.35$, $D_n(s)=s^n-T_n(s)$ and set
\begin{equation*}
 \epsilon=10^{-5}\left(3+\left\lfloor
 10^5(2n+1+n(c_*-1))(c_*-1)^2/D_n(c_*)\right\rfloor\right).
\end{equation*}
On $0\le s\le u_n$ the two polynomial pieces satisfy
\begin{equation*}
 (s^2-\tau)\omega s^n\le(1-\tau)T_n(s)+2(s-1)+\epsilon D_n(s).
\end{equation*}
Integrate, using $n(1-\tau)+2<0$ and $\av s\ge1$. By \eqref{traceZ}, $\mathcal B_n<2.15$ in this range. Thus for $\ell>0$,
\begin{align}
 \tr[B(G+\ell I)]/n&\le J(q,w),\label{trgroup}\\
 J(q,w)&=w+\epsilon(1-w)+\tau(q-w)+\ell[1+2.15(1-w)].\nonumber
\end{align}
Here $\tr(BG)/n=\E_\pi\omega s^2$. Suppose $A\le\beta$, $w\ge w_0>0$. Applying the arithmetic--geometric mean inequality to $B^{1/2}(G+\ell I)B^{1/2}$ yields
\begin{equation}\label{det}
 0\le\log J(q,w_0)+\tfrac2n\log(\beta w_0)-\overline{\log(x_i+\ell)}
\end{equation}
provided $nw_0(\tau+\epsilon-1)>2J(1,w_0)$. This condition makes the upper bound decreasing in $w$ up to $q$. The matrices need not commute.

\subsection{Three restrictions on the same spectrum}
Let $I_1$ be a Bernoulli variable with conditional mean $\omega$ given $\theta$. Independently of this pair take $U$ with density $nu^{n-1}$ on $(0,1)$. Then $Y=\sqrt{n+2}\,U r(\theta)\theta$ is isotropic and uniform on $\sqrt{n+2}\,T$, with $\E[I_1YY^\T]=G$. Write
\begin{equation*}
 H(q)=-q\log q-(1-q)\log(1-q),\quad
 K(q,x)=q\log(q/x)+(1-q)\log((1-q)/(1-x)).
\end{equation*}
For any subset $S$ of eigenvectors, the projection $Y_S$ is even log-concave by Pr\'ekopa's marginal theorem \cite{Prekopa,SW}. Its entropy is at least $1.2296|S|$ by Proposition~\ref{trans}. For $0<q<1$ the mutual information identity and the Gaussian maximum entropy bound \cite{CT} give
\begin{align*}
 h(Y_S)&\le H(q)+q h(Y_S\mid I_1=1)+(1-q)h(Y_S\mid I_1=0)\\
 &\le H(q)+\frac{|S|}{2}\log(2\pi\en)
  +\frac12\sum_{i\in S}\left[q\log\frac{x_i}q+
                   (1-q)\log\frac{1-x_i}{1-q}\right].
\end{align*}
Only the unconditional projection needs to be log-concave. The conditional densities are bounded by the unconditional density divided by the respective group probabilities, and have compact support, so these entropies are finite. The conditional means vanish by symmetry, and the diagonal entries are $x_i/q$ and $(1-x_i)/(1-q)$. Thus
\begin{equation*}
 \sum_{i\in S}K(q,x_i)\le2H(q)+|S|[\log(2\pi\en)-2(1.2296)] .
\end{equation*}
Choosing the set of all positive contributions after subtracting $.37868$ gives
\begin{equation}\label{klgrp}
            \overline{[K(q,x_i)-.37868]_+}\le2H(q)/n.
\end{equation}
If $q<1$, both conditional laws have densities, so $0<x_i<1$. If $q=1$, use $x_i=1$ and $K(1,1)=0$.

It is important here that the whole subset of directions shares one group label. Estimating each coordinate separately would pay $H(q)$ once per coordinate, losing the factor $1/n$ in \eqref{klgrp}.

With independent $V\sim\mathrm{Gamma}(n,1)$, the vector $Vr(\theta)\theta/\sqrt{n+1}$ has covariance $I$ and log-concave density proportional to $\exp(-\sqrt{n+1}\|x\|_T)$. For symmetric $D$ put $F_D=r^2\theta^\T D\theta$, so $\E_\pi F_D=\bar D=\tr D/n$. With $B_4=\E V^4/(n+1)^2=n(n+2)(n+3)/(n+1)$, \eqref{qv} gives
\begin{equation*}
 B_4\Var_\pi F_D+(B_4-n^2)\bar D^2=\Var(V^2F_D/(n+1))\le8\tr(D^2).
\end{equation*}
Separating the trace yields
\begin{align}
 \Var_\pi F_D&\le L_0\tr[(D-\bar D I)^2]/n+D_0\bar D^2,\label{vargrp}\\
 L_0&=\frac{8(n+1)}{(n+2)(n+3)},\qquad D_0=\frac{4n+2}{(n+2)(n+3)}.\nonumber
\end{align}
Now $\Cov(I_1,F_D)=\tr[D(G-mI)]/n+\bar D(m-q)$. Apply Cauchy--Schwarz with $D=(G-mI)/L_0+(m-q)I/D_0$. This gives
\begin{equation}\label{disp}
          \overline{(x_i-m)^2}\le L_0[q(1-q)-(m-q)^2/D_0].
\end{equation}

A third estimate controls concentrations near the small eigenvalues. Put
\begin{equation*}
 \rho=\frac{(n+2)^2}{n(n+4)},\qquad C=1-\frac{\rho(1+D_0)-1}{\rho L_0}.
\end{equation*}
Suppose $q\in[p,p']\subset(0,1)$ and there is $t>-\log p$ such that, with $f_t=t-1+e^{-t}$,
\begin{equation}\label{qtest}
 f_t<(1-p')t,\qquad
 \frac{t-2+(t+2)e^{-t}}{f_t}\le1+\frac{p'\log p'}{1-p'}.
\end{equation}
Then for every $u\ge0$,
\begin{equation}\label{quant}
 \overline{(p+Cu-x_i)_+^2}\le\rho L_0\eta+Cu^2,\quad
 \eta=(1-p)^2[(t^2-2f_t)/f_t^2-1].
\end{equation}
To prove this, let $D\succeq0$ be nonzero and let $F$ be the distribution function of $Q=Y^\T D Y/n$. The sublevel sets and Brunn--Minkowski give log-concavity of $F$. Hence $V(s)=F^{-1}(e^{-s})$ is decreasing and convex, and $V(E)$ has the law of $Q$ for a standard exponential $E$. With $c=-\log q$ and $R_t(s)=(t-s)_+$, we claim
\begin{equation*}
 \E[(1-I_1)Q]\le\E[\one_{E<c}V(E)]
       \le (1-q)\E[R_t(E)V(E)]/f_t .
\end{equation*}
The first inequality selects the largest $1-q$ fraction. For the second, the function $\one_{s<c}-(1-q)R_t(s)/f_t$ has mean zero under the exponential law and signs $-,+,-$ by \eqref{qtest}. Its first moment is nonnegative by the other inequality in \eqref{qtest}. Subtract from $V$ its secant through the two sign changes. The resulting product is nonpositive and the secant has nonpositive slope, proving the claim.

Centering gives $\Cov(1-I_1,Q)\le\sqrt{\eta\Var Q}$ since $\E R_t(E)^2=t^2-2f_t$. By \eqref{vargrp} and $\E Q^2=\rho\E_\pi F_D^2$ the variance is at most $\rho L_0(\tr D^2/n-C\bar D^2)$. In the eigenbasis of $G$ take diagonal entries $d_i\ge0$ for $D$. Thus
\begin{equation*}
 2\overline{d_i(p-x_i)}\le\rho L_0\eta+\overline{d_i^2}-C\bar d^2.
\end{equation*}
Use $\bar d^2\ge2u\bar d-u^2$ and take $d_i=(p+Cu-x_i)_+$ to get \eqref{quant}.

\subsection{Scalar verification of the determinant inequality}
On $[p,p']$ put $z=1-R_*^2(1-p)$ and $D(x)=\inf_{q\in[p,p']}[K(q,x)-.37868]_+$. The infimum is attained at the nearest point of $[p,p']$ to $x$. Each certificate supplies a majorant
\begin{equation}\label{dual}
\begin{split}
 -\log(x+\ell)\le{}&a_1+b_1(x-z)+c_1(x-z)^2+e_1D(x)\\
                   &+\sum_u d_u(p+Cu-x)_+^2,\qquad 0<x<1 ,
\end{split}
\end{equation}
where $c_1,e_1,d_u\ge0$. Terms using \eqref{quant} occur only when \eqref{qtest} holds. If $p'=1$ the inequality extends to $x=1$. Write $y=q-p$ and $J_0=J(p,w_0)$. Averaging \eqref{dual} and using tangents to the logarithm and the binary entropy, the right side of \eqref{det} is at most
\begin{align*}
 &\log J_0+\tau y/J_0+\tfrac2n\log(\beta w_0)+a_1+b_1(m-z)\\
 &\quad+c_1[(m-z)^2+L_0q(1-q)-(L_0/D_0)(m-q)^2]\\
 &\quad+\tfrac{2e_1}n[H(p)+yH'(p)]+\sum_u d_u(\rho L_0\eta+Cu^2).
\end{align*}
This polynomial is concave in $m$. Its derivative at $m=z+R_*^2 y$ is affine in $y$ and is checked to be nonpositive at both endpoints. By \eqref{grp} we may substitute this lower bound for $m$. Discard any negative quadratic coefficient in $y$ and check strict negativity at both endpoints. This contradicts \eqref{det} throughout the interval.

\begin{proof}[Completion of Proposition~\ref{sectionest}]
Suppose $a\ge a_*(d_n)$, $23\le n\le57$. Then $d_n\le1-\gamma<.026$. On a closed subinterval $[d_i,d_o]$ for $1-\gamma$, take $k=1-d_i$. By \eqref{boost} and $\delta\le1-d_n$,
\begin{equation*}
 w\ge\max\{(1-d_o)^{n(1+g_n)/5},[(1-d_o)/(1-d_n)]^n\}.
\end{equation*}
Choose $w_0$ below this bound. Use \eqref{pair} for $\beta$, or Lemma~\ref{first} on the initial interval when $d_n=0$. The verification in Appendix~\ref{verification} covers the entire range with the strict determinant comparison just proved. Separately, for $47\le n\le52$ apply the same argument to $[0,.004]$ using only the first lower bound for $w$ and $A<e^{-2.30}$. Thus $\gamma<.996$ independently of $a$. Equation \eqref{pair} with $k=.996$ gives $A<e^{-3.37}$, as asserted.
\end{proof}

\section{An angular normalization}\label{position}
We turn to the upper bound for $b$. Throughout the rest of the main text $K$ is arbitrary, $n\ge47$ and $0<a\le a_*$. We use $a_*=a_*(d_n)$ through dimension $474$ and $a_*=.18934n$ thereafter. The symbols for positions in Sections~\ref{geo}--\ref{matrix} will no longer be needed.

\begin{lemma}\label{angpos}
There is a linear image of $K$ such that, writing $S=C_K$ and $Y$ for a uniform point of $\sqrt{n+2}\,K$, we have $\tr S=n$ and
\begin{equation*}
 R=|Y|/\sqrt n,\quad X=Y/R,\quad b_*=\E R^{-1},\quad
 \E_* F=b_*^{-1}\E(R^{-1}F),\qquad \E_*XX^\T=I .
\end{equation*}
The law of $\theta=X/\sqrt n$ under $\E_*$ is $f\dif\sg$, where
\begin{equation}\label{ang}
 f=\rho_K^{n-1}/\av{\rho_K^{n-1}},\quad \Pi_2 f=0,\quad
 \av{f\log f}\le a,\qquad z=\Rad f\le z_+:=\sqrt{\pi(1+2/n)}e^{1.5a_* /(n-1)} .
\end{equation}
\end{lemma}
\begin{proof}
Maximize $\av{\rho_K^{n-1}}/\vrel(K)^{1-1/n}$ over linear images with $\tr S=n$ and $s_-I\preceq S\preceq s_+I$. This is a compact family by polar decomposition.
Indeed we may start with $C_K=I$, and the permitted linear maps $P$ have $PP^\T=S$ with all their singular values in a fixed compact subinterval of $(0,\infty)$. The functional is continuous there. The trace constraint removes the homothety direction. Use successive intervals starting at $47$ with the indicated right endpoints.
\begin{center}\small
\begin{tabular}{c*{10}{c}}\toprule
End&50&51&52&54&57&64&78&277&474&$\infty$\\\midrule
$s_-$&.88&.88&.85&.85&.82&.775&.775&.80&.775&.548\\
$s_+$&2&1.93&2&1.93&1.93&1.93&1.85&1.85&1.85&1.40\\\bottomrule
\end{tabular}
\end{center}
Put $\Delta=-\frac12\log\det S$. Polar integration gives the asserted angular law and the objective is a dimensional constant times $b_*\vrel(K)^{1/n}$. By Jensen $b_*\ge1$. Comparison with $S=I$ gives $\Delta\le n\log b_*$. Initially use the chord bound for $\log$ and the variance bound on an interval to get
\begin{equation*}
 \Delta\le\Delta_+=-\frac{n[(1-s_-)\log s_++(s_+-1)\log s_-]}{2(s_+-s_-)},
 \quad \|S-I\|_{\HS}^2\le D^2=n(1-s_-)(s_+-1).
\end{equation*}
Set $Q=R^2$, $\xi=(n+3)(n+4)/[(n+1)(n+2)]-1$. For the isotropic vector $S^{-1/2}Y$, the radial replacement in the proof of \eqref{vargrp} preserves second moments and multiplies fourth moments by $1+\xi$. To see how it affects the trace, let $F_D=(S^{-1/2}Y)^\T D(S^{-1/2}Y)$. The variance after replacement is
\begin{equation*}
 (1+\xi)\E F_D^2-(\tr D)^2
     =(1+\xi)\Var F_D+\xi(\tr D)^2\le8\tr(D^2).
\end{equation*}
In particular the loss is smaller in the scalar direction. Substituting $D=S/n$ bounds $\Var Q$. Hence the covariance operator of its quadratic forms is bounded above by
\begin{equation*}
 \Gamma=\frac{8\Id-\xi|I\rangle\langle I|}{1+\xi},\qquad
 \Var Q\le v:=\frac{1+8(n+D^2)/n^2}{1+\xi}-1.
\end{equation*}
Set $L=e^{-(a_*+\Delta_+)/n}\le\vrel(K)^{1/n}$. Volume comparison gives
\begin{equation}\label{smallball}
 \Prob(R\le u)\le(n/(n+2))^{n/2}(u/L)^n.
\end{equation}
For $R\ge u$ expand $R^{-1}$ about $Q=1$. The coefficient of $(Q-1)^2$ in the exact remainder is $(R+2)/(2R(1+R)^2)$. Below $u<1$ the excess over the resulting quadratic is at most $1/R-1/u$ by monotonicity of that quadratic there. Thus
\begin{equation}\label{bplus}
 b_*\le b_+:=\min_u\left[1+\frac{u+2}{2u(1+u)^2}v+
 \frac{(n/(n+2))^{n/2}}{(n-1)u}(u/L)^n\right].
\end{equation}
For the finite range use $u=.700,.706,\ldots,.994$, update $\Delta_+$ to $\min(\Delta_+,n\log b_+)$ and recompute $L$, five times.

Let $D_f=b_*^{-1}\E R^{-3}YY^\T$. For an eigenvector $e$ of $S$ with eigenvalue $s$, the covariance of $(e\cdot Y)^2/s$ and $Q$ is at most
\begin{equation*}
 t=\frac{8s_+-n\xi+\sqrt{(8-\xi)(8(n+D^2)-n^2\xi)}}{2n(1+\xi)}.
\end{equation*}
In fact, denote the covariance operator of $F_D$ by $\mathcal C_0$. It satisfies $0\preceq\mathcal C_0\preceq\Gamma$. On the range of $\Gamma$ put $P=\Gamma^{-1/2}\mathcal C_0\Gamma^{-1/2}$ and set $P=0$ on the orthogonal complement. For $x=\Gamma^{1/2}(ee^\T)$ and $y=\Gamma^{1/2}(S/n)$ the covariance is $\ip{x}{Py}$. Apply
$2\ip{x}{Py}\le\ip{x}y+|x||y|$ for $0\preceq P\preceq I$, since $\|2P-I\|\le1$. Jensen with weight $(e\cdot Y)^2/s$ gives $e^\T D_f e\ge s/[b_+(1+t)^{3/2}]$. In the other direction power means under $n(e\cdot\theta)^2\dif\sg$ give
\begin{equation*}
 s\ge(e^\T D_f e)^{(n+2)/(n-1)}L^{3n/(n-1)}.
\end{equation*}
For clarity, put $J=\av{\rho_K^{n-1}}$. Under cone probability the mean square of $\rho_K$ is one by \eqref{coneC}, so $J/\vrel(K)=\E_{\pi_K}\rho_K^{-1}\ge1$. Under the probability $n(e\cdot\theta)^2\dif\sg$ the moments of $\rho_K$ of orders $n-1$ and $n+2$ are $J e^\T D_f e$ and $\vrel(K)s$, respectively. Taking powers and using $\vrel(K)\ge L^n$ proves the displayed bound. The checks in Appendix~\ref{verification} give
\begin{equation}\label{inward}
 \alpha=b_+(1+t)^{3/2}<s_+,\qquad s_-<L^{3n/(n-1)}
\end{equation}
for the finite range. Section~\ref{large} verifies these inequalities with a different $t$ for the last interval.

To compute the first variation let $P_\epsilon=e^{\epsilon H}$ for symmetric $H$. Changing variables in the integral of $|x|^{-1}$ over $P_\epsilon K$, the ratio of the new objective to the original one is
\begin{equation*}
 (\det P_\epsilon)^{1/n}\int_{\sph}|P_\epsilon\theta|^{-1}
                                  f(\theta)\dd\sg(\theta).
\end{equation*}
The logarithmic derivative at zero is $\tr[H(I-D_f)]/n$. At a boundary maximum compress all active upper eigenspaces and expand all active lower eigenspaces. Both contributions are positive by \eqref{inward}. Choose the rates to preserve trace to first order when both bounds are active. With just one active bound a common rescaling preserves trace and keeps the active eigenvalues moving inward since $\tr S=n$. Rescaling does not affect the objective. This proves interiority. Every symmetric $H$ is now admissible after a scalar correction, whose derivative has zero pairing with $I-D_f$ since $\tr D_f=n$. Thus $D_f=I$. The weighted Jensen bound in each eigenvector of $S$ now gives $S\preceq\alpha I$.

Dilate to a body $\widetilde K$ with $\rho_{\widetilde K}^{n-1}=f$. Comparison of the maximum with the image having covariance $I$ gives $A'=\vrel(\widetilde K)\le e^{a/(n-1)}$. Jensen under $f\dif\sg$ gives $\av{f\log f}\le(n-1)\log A'$. Power means give $C_{\widetilde K}\succeq I/A'$. An even log-concave density on the line with standard deviation $\sigma_0$ has value at zero at most $1/(\sqrt2\sigma_0)$, by comparison with a double exponential of the same peak. Applied to the uniform law of $\widetilde K$ this yields $z\le(2M/n)\sqrt{(n+2)/2}(A')^{3/2}$, proving \eqref{ang}.
\end{proof}

\section{Transport of an angular field}\label{field}
Set $\rho_J=z$. The body $J=I\widetilde K$ is convex and $\A(J)=b$. Let $G=r\theta$ be standard Gaussian and put $U=r[(z-1)\theta-\gr z]$. Decompose $U$ into odd angular degrees, grouped in consecutive blocks with least degrees $j=3,5,7$ or $j=3,5$, with the last block unbounded. The degree-one part vanishes by \eqref{ang} and the harmonic calculation below. Write $U^{[j]}$ for each block. Assume
\begin{equation}\label{costs}
 \sup_{|e|=1}\E|U^{[j]}\cdot e|^2\le d_j,\quad
 \E|U^{[j]}|^2\le ae_j,\quad \tfrac n2\av{z^4-1}\le aU_0 .
\end{equation}
For $0\le\lambda<3/4.6$ define
\begin{align}
 c_j&=\frac{.8}{j(1-\lambda)-1.6\lambda},\qquad d_*=\sum_j c_jd_j,\nonumber\\
 F_\lambda(r_*)&=\sup_{0<x\le r_*}\{x^2-\ell(x)/d_*\},\qquad
 C_\lambda(r_*)=U_0+F_\lambda(r_*)\sum_j c_je_j .\label{cost}
\end{align}
We may use strictly positive upper bounds for $d_j$. The distinction between the directional and total energies in \eqref{costs} enters exactly at \eqref{cost}.

\subsection{Two elementary facts about the field}
The power $z^3$ in the next argument cancels the denominator in the angular derivative and makes the field linear in $z$ up to a constant term. If $\Psi(x)=\|x\|_J^2/2$, then $\Psi(r\theta)=r^2/(2z(\theta)^2)$. Differentiating the radial and angular parts separately gives
\begin{equation}\label{supportplane}
 \nabla\Psi(r\theta)=r(z^{-2}\theta-z^{-3}\gr z),\qquad
 \nabla\Psi(z^3 G)=r(z\theta-\gr z)=G+U .
\end{equation}
This is a statement at almost every direction. A positive Lipschitz radial function gives differentiability at almost every $\theta$. Convexity then gives a global supporting plane at each such point. The same plane can be tested at any point coupled to $G$.

A second fact is that $\E UG^\T=0$. Indeed the quadratic moment of $z$ is that of the constant function, since $\Rad$ preserves constants and the quadratic space. One can see the cancellation directly, without the spectral calculation of Section~\ref{harm}. For standard coordinate vectors $e_i$, integration by parts gives
\begin{align*}
 \av{(\gr z)_i\theta_j}
 &=-\av{z\,\mathrm{div}_S\!\left(\theta_j(e_i-\theta_i\theta)\right)}\\
 &=-\av{z(\delta_{ij}-n\theta_i\theta_j)}=0 .
\end{align*}
The radial term vanishes since $\av{(z-1)\theta_i\theta_j}=0$. The same computation shows that $U$ has no angular projection of degree one at any radius. The mean normalization $\av z=1$ and the quadratic normalization are both being used.

\begin{lemma}[Angular and Gaussian projections]\label{Hermblocks}
Let $N$ be an odd vector field in the Gaussian Sobolev space $W^{1,2}$, and assume $\E NG^\T=0$. Decompose each component using the angular blocks of \eqref{costs}, adding degree one to the block starting at three. Then
\begin{equation*}
 \E\|DN\|_{\HS}^2\ge \sum_j j\,\E |N^{[j]}|^2,\qquad
 \E(U_i N_i)=\sum_j\E(U_i^{[j]}N_i^{[j]}).
\end{equation*}
\end{lemma}
\begin{proof}
At fixed radius use orthogonality in $L^2(\sg)$. The Dirichlet integral splits in the same blocks since in polar coordinates the squared gradient is $|\partial_r N_i|^2+r^{-2}|\gr N_i|^2$ and the angular projections commute with the spherical Laplacian. First do this for polynomials and then pass to $W^{1,2}$ by Gaussian polynomial approximation \cite{Janson,BGL}.

A polynomial of total degree $m$ restricts on each sphere to a sum of angular harmonics of degrees at most $m$. Hence a block starting at $j$ is orthogonal to all Hermite degrees below $j$. The exception to check is the first block, where oddness eliminates degrees zero and two and $\E NG^\T=0$ eliminates degree one. This last assertion is about a Gaussian integral over all radii. In particular an angular degree-one function with nonlinear radial dependence may remain. The Hermite identity $\E|\nabla g|^2=\sum_{m\ge0}m\|g_m\|_2^2$, where $g_m$ is the Gaussian chaos of order $m$, proves the estimate. The product identity follows by angular orthogonality alone.
\end{proof}

\subsection{A comparison valid along the entire interpolation}
\begin{proposition}\label{fieldprop}
Let $Y_t$ have density $(2\pi)^{-n/2}Z_t^{-1}e^{-\Phi_t}$, where
\begin{equation*}
 \Phi_t(x)=(1-t)|x|^2/2+t\|x\|_J^2/2,\quad 0\le t\le1.
\end{equation*}
For $r_*\ge1$, if $s_t=\|\Cov Y_t\|_{\op}^{1/2}\le r_*$, then
\begin{equation}\label{comparison}
 \log Z_t+\lambda\Ax(Y_t)\le aC_\lambda(r_*).
\end{equation}
In particular $b\le aC_\lambda(r_*)/\lambda$ for $\lambda>0$ when $s_1\le r_*$.
\end{proposition}
\begin{proof}
\emph{Step 1. The affine part of the transport.}
Under $x\mapsto u^{-1/2}x$ the integral of $e^{-u\Phi_t}$ scales by $u^{-n/2}$. Differentiating at $u=1$ gives $\E\Phi_t(Y_t)=n/2$ and $h(Y_t)=h_G+\log Z_t$. We first carry out the calculation under the smoothness and Hessian bounds of Lemma~\ref{analytic}(T). Step 4 gives the exact error for the approximating potentials.

Use Proposition~\ref{trans}(iii) to choose $B\succ0$ so that $G+N$ transports $G$ to $B^{-1}Y_t$ with mean derivative $I$. The uniqueness of the convex-gradient transport and evenness of both measures imply oddness of the map. By Gaussian integration by parts $\E NG^\T=\E DN=0$. In a basis of eigenvectors of $B$ denote its eigenvalues by $\beta_i$. Write $D=h_G-h(B^{-1}Y_t)$. The identities we need are
\begin{align}
 D&=\log\det B-\log Z_t\ge \E\|DN\|_{\HS}^2/3.2,\label{affD}\\
 \Cov Y_t&=B(I+\E NN^\T)B,\label{affcov}\\
 \Ax(Y_t)&=D+\tfrac12\log\det(I+\E NN^\T)
          \le D+\tfrac12\E|N|^2 .\label{affent}
\end{align}
The covariance identity follows by expanding the square before taking the expectation. It gives $B^2\preceq\Cov Y_t$ and hence $\beta_i\le s_t$. No commutation of $B$ and $\E NN^\T$ is needed.

\emph{Step 2. The two supporting planes.}
For any vector $y$, convexity and \eqref{supportplane} give
\begin{align*}
 |y|^2/2&\ge G\cdot y-|G|^2/2,\\
 \Psi(y)&\ge (G+U)\cdot y-r^2 z^4/2 .
\end{align*}
The second intercept is $-\Psi(z^3G)$ by Euler's identity. Multiply by $1-t$ and $t$ and substitute $y=B(G+N)$. The terms with $G_iN_i$ and $U_i G_i$ vanish in expectation. Since $\E r^2=n$ and the direction and radius are independent,
\begin{equation*}
 \tfrac n2\ge\tr B+\sum_i\beta_i\E[t U_iN_i]
                  -\tfrac n2-\tfrac{tn}2\av{z^4-1}.
\end{equation*}
Subtract $n$ from the trace and use
$\tr B-n=\sum_i\ell(\beta_i)+D+\log Z_t$. This leaves
\begin{equation}\label{precomplete}
 \log Z_t\le aU_0-\sum_i\ell(\beta_i)-D-\sum_i\beta_i\E[tU_i N_i].
\end{equation}
We used $0\le t\le1$ and $\av{z^4}\ge1$. The remainder $U_0$ is of second order in $z-1$, a consequence of $\av{z-1}=0$.

\emph{Step 3. Optimizing the nonlinear part.}
Add $\lambda\Ax(Y_t)$ to both sides and use \eqref{affD} and \eqref{affent}. In the $i$th component and block $j$, let
\begin{equation*}
 x_{ij}=\beta_i\|tU_i^{[j]}\|_2,\qquad y_{ij}=\|N_i^{[j]}\|_2,\qquad
 q_j=j(1-\lambda)/3.2-\lambda/2.
\end{equation*}
Lemma~\ref{Hermblocks} and Cauchy--Schwarz bound the terms involving $N$ by $\sum_{i,j}(x_{ij}y_{ij}-q_j y_{ij}^2)$. Since $q_j>0$ in the specified range,
\begin{equation*}
 x_{ij}y_{ij}-q_j y_{ij}^2
 =\frac{x_{ij}^2}{4q_j}
   -q_j\left(y_{ij}-\frac{x_{ij}}{2q_j}\right)^2,\qquad
 (4q_j)^{-1}=c_j .
\end{equation*}
Consequently
\begin{align*}
 \log Z_t+\lambda\Ax(Y_t)&\le aU_0+
       \sum_i\big[\beta_i^2 E_i-\ell(\beta_i)\big],\\
 E_i&=\sum_j c_j\E|tU_i^{[j]}|^2,\qquad
 0\le E_i\le d_*,\qquad \sum_i E_i\le a\sum_j c_j e_j .
\end{align*}
For $E_i>0$ divide the summand by $E_i$. Since $\ell\ge0$, its quotient is at most $\beta_i^2-\ell(\beta_i)/d_*\le F_\lambda(r_*)$. A zero term $E_i$ contributes at most zero. When $r_*\ge1$, $F_\lambda(r_*)\ge1$ by testing at one, so summing proves \eqref{comparison}. We use only this range.

\emph{Step 4. Approximation.}
For $\epsilon>0$ put
\begin{equation*}
 \Phi_{t,\epsilon}(x)=
 \left[\inf_{y}\left(\Phi_t(y)+\frac{|\cdot-y|^2}{2\epsilon}\right)\right]
       *\varphi_\epsilon(x)+\epsilon|x|^2/2,
\end{equation*}
where $\varphi_\epsilon$ is an even smooth approximate identity supported on the ball of radius $\epsilon$. The infimal convolution is convex with Lipschitz gradient of constant at most $1/\epsilon$, as follows from the variational inequality for its minimizer. Thus the new Hessian lies between $\epsilon I$ and $(1/\epsilon+\epsilon)I$. Since $\Phi_t$ lies between two positive quadratic multiples of $|x|^2$, the approximations have common lower and upper bounds $c|x|^2-C$ and $C(1+|x|^2)$ for $0<\epsilon\le1$. Their normalized laws $Y^\epsilon$ converge in entropy and second moments by dominated convergence. In particular
\begin{equation*}
 h(Y^\epsilon)-h_G\longrightarrow\log Z_t,\qquad
 \varepsilon_t=\E\Phi_t(Y^\epsilon)-n/2\longrightarrow0.
\end{equation*}
In Steps 1--3 use $Y^\epsilon$ as target, replace $\log Z_t$ by $h(Y^\epsilon)-h_G$ and keep both supporting planes of the original potential. The right side of \eqref{precomplete} acquires only the extra term $\varepsilon_t$. For any $\delta'>0$ the covariance estimate gives $\beta_i\le r_*+\delta'$ for small $\epsilon$. Send $\epsilon$ to zero and then $\delta'$ to zero, using continuity of the scalar supremum in \eqref{cost}. No convergence of the optimizing matrices is required. Finally $Z_1=\av{z^n}\ge1$ and \eqref{coneC} gives $\Ax(Y_1)=b$.
\end{proof}

\subsection{Controlling covariance before the endpoint}

\begin{lemma}[First contact]\label{barrier}
Put
\begin{equation*}
 \chi_n=\frac{\Gamma((n-1)/2)^2}{\Gamma(n/2)\Gamma((n-2)/2)},\qquad
 c_*=\left(\chi_n/\sqrt{1-1/n}\right)^{n-1}.
\end{equation*}
If $c_*<1$, $n-2>3z_+^2$, $r_*>\sqrt2$ and
\begin{equation}\label{barrierineq}
 \log(c_*r_*/\sqrt\pi)>a_* C_0(r_*),
\end{equation}
then $s_1<r_*$.
\end{lemma}
\begin{proof}
For $t\le1/2$ the potential has convexity modulus at least $1/2$, hence $s_t\le\sqrt2$ by the Brascamp--Lieb variance inequality \cite{BL}, or its extension by smoothing for the present convex potentials. For $t\ge1/2$, two equatorial integrations give
\begin{equation*}
 \Rad z(v)=\chi_n\int(1-(\theta\cdot v)^2)^{-1/2}f(\theta)\dd\sg(\theta)
       \ge\chi_n/\sqrt{1-1/n}.
\end{equation*}
Indeed the first coordinate of a random point after two equatorial steps has the distribution of a coordinate on $\mathbb S^{n-2}$, giving the displayed density ratio. The last inequality uses \eqref{ang}. On $(0,z_+]$ the function $(1-t+tz^{-2})^{-(n-1)/2}$ is increasing and convex under the stated condition. Here are the details of the marginal estimate. Put $m=n-1$ and $F_t(x)=(1-t+tx^{-2})^{-m/2}$. Then
\begin{equation*}
 F_t'(x)=mtx^{m-1}((1-t)x^2+t)^{-m/2-1},
\end{equation*}
and $F_t''$ has the sign of $(m-1)t-3(1-t)x^2$ for $x>0$. Let $p_v$ be the density of $v\cdot Y_t$. Polar integration on $v^\perp$, followed by Jensen, gives
\begin{equation*}
 \sqrt{2\pi}\,Z_t p_v(0)=\Rad(F_t(z))(v)
 \ge F_t(\Rad z(v))\ge F_t(c_*^{1/m})\ge c_*.
\end{equation*}
The final inequality uses $c_*^{1/m}\le1$. Each marginal is even log-concave. By the one-dimensional comparison in Appendix~\ref{rows}, $p_v(0)\sqrt{\Var(v\cdot Y_t)}\le1/\sqrt2$, hence $s_t\le\sqrt\pi Z_t/c_*$. The map $t\mapsto s_t$ is continuous by a common Gaussian majorant for the densities times $1+|x|^2$. If $s_1\ge r_*$, the first contact occurs at a parameter $t>1/2$. At this point
\begin{equation*}
 \log(c_*r_*/\sqrt\pi)\le\log Z_t\le a C_0(r_*)\le a_* C_0(r_*),
\end{equation*}
contradicting \eqref{barrierineq}. Only the covariance needs to vary continuously in this argument.
\end{proof}

\section{The harmonic energy of the field}\label{harm}
We give the spectral identities and derive the two kinds of estimates in \eqref{costs}. All norms of angular functions use probability measure. Put $\lambda_j=j(n+j-2)$. On even spherical harmonics of degree $j$, the Funk transform has multiplier
\begin{equation}\label{funk}
 \eta_0=1,\qquad \eta_{j+2}=-\frac{j+1}{n+j-1}\eta_j.
\end{equation}
The scalar action on each degree is the Funk--Hecke formula \cite{DX,Groemer}. With the equatorial probability normalization it suffices to evaluate $(x_1+\mi x_2)^j$ at $e_1$ and average it on the orthogonal equator. The ratio follows from the even coordinate moments there.

We will also need the following normalization of the tensor and spherical inner products. If $P,Q$ are trace-free symmetric tensors of order $j$, set
$N_j=\prod_{i=0}^{j-1}(1+2i/n)$. Then
\begin{equation}\label{pairing}
 \av{P[(\sqrt n\theta)^j]\,Q[(\sqrt n\theta)^j]}
                 =\frac{j!}{N_j}\ip{P}Q .
\end{equation}
Indeed for a standard Gaussian, the radial moment of order $2j$ is $n^j N_j$. Wick's formula \cite{Janson} pairs the $2j$ indices. A pairing within either tensor contracts a trace and vanishes. Exactly $j!$ pairings join one tensor to the other. Dividing by the radial moment proves \eqref{pairing}. This argument also explains why all suprema below are over the whole unit sphere of the trace-free tensor space. An estimate for individual basis coefficients would lose a dimension factor.

\subsection{How two adjacent harmonics combine}
Let $P$ be a solid harmonic of degree $i$ and $P|_{\sph}=Z$. On the sphere
\begin{equation*}
 \theta_e Z=\Pi_{i+1}(\theta_e Z)+\frac{\partial_eP}{n+2i-2},
 \qquad (Z\theta-\gr Z)\cdot e=(i+1)\theta_e Z-\partial_eP ,
\end{equation*}
where $\theta_e=e\cdot\theta$.
For the first identity apply the Euclidean Laplacian to $x_eP$. Its value is $2\partial_eP$, while the Laplacian of $|x|^2\partial_eP$ is $2(n+2i-2)\partial_eP$. Subtracting the indicated multiple leaves a harmonic polynomial. The second identity follows by separating the radial derivative of $P$ from its Euclidean gradient. For odd output degree $j$, the inputs $i=j-1$ and $i=j+1$ therefore contribute with coefficients $j\eta_{j-1}$ and $-(n+j-2)\eta_{j+1}$, respectively. These are equal by \eqref{funk}. This proves \eqref{preview} for $j\ge3$. The constant subtraction in $U$ and $\Pi_2 f=0$ remove degree one.

For example the degree-five component in direction $e$ has the two coefficients
\begin{equation*}
 5\eta_4=\frac{15}{(n-1)(n+1)},\qquad
 -(n+3)\eta_6=\frac{15}{(n-1)(n+1)}.
\end{equation*}
Thus its directional energy involves the square of a \emph{single} projection of $\theta_e(f_4+f_6)$, where $f_i=\Pi_i f$. It includes the inner product of the two summands. This is why the directional estimates later involve a mixed moment of $X_e$ and a harmonic polynomial, even though the total energy will be diagonal in the input degrees.

The calculation first applies to finite sums. For general $f$ the projections converge in $L^2$, and $(1+\lambda_i)\eta_i^2$ is bounded in the dimensions at hand by \eqref{funk}. Hence the angular fields converge in $L^2$ by the spectral description of $W^{1,2}(\sph)$ \cite{DX}. Equivalently one may use a heat regularization of $f$ and pass to the limit.

The total squared norm coming from $z_i=\Pi_i z$, $i\ge4$, is $n(1+\lambda_i)\|z_i\|_2^2$. Its fraction in degree $i+1$ is
\begin{equation}\label{split}
                  p_i=\frac{(i+1)^2(n+i-2)}{(n+2i-2)(1+\lambda_i)} .
\end{equation}
Indeed $\sum_e\|\partial_e P\|_2^2=(i^2+\lambda_i)\|Z\|_2^2$ in an orthonormal basis. Subtracting the lower projections of $\theta_e Z$ proves \eqref{split}.
In detail their summed squared norm is
$(i^2+\lambda_i)\|Z\|_2^2/(n+2i-2)^2=i\|Z\|_2^2/(n+2i-2)$. The complementary fraction is multiplied by $(i+1)^2$ in the vector field. The full norm before multiplication by the Gaussian radial variable is $(1+\lambda_i)\|Z\|_2^2$, since the radial and tangential vectors are perpendicular. Fields from distinct degrees are orthogonal after summing over components, by integration by parts. Since they share at most one output degree, orthogonality also holds within each output after that sum. Formula \eqref{preview} retains the cross term in a single direction.

\subsection{Low degrees from heat flow}
For a unit symmetric trace-free tensor $P$ of order $j$, let $P[X^j]$ denote full contraction with $X^{\otimes j}$. Take uniform bounds
\begin{equation*}
 \E_*P[X^j]^2\le A_j,\qquad A_0=A_1=1,\qquad
 M_j=\|\tf\E_* X^{\otimes j}\|_{\HS}.
\end{equation*}
Appendix~\ref{moments} supplies $A_2,\ldots,A_5$. For $j=4,6$ put
\begin{equation*}
 \mathfrak C_j=\frac{\lambda_j^2\eta_j^2 n^{j-2}}{j!}
       \prod_{i=0}^{j-1}(1+2i/n),\qquad
 W_j=\lambda_j^2\|z_j\|_2^2=\mathfrak C_j n^{2-j}M_j^2.
\end{equation*}
For the identity, dualize \eqref{pairing} on the harmonic subspace. For any $g\in L^2(\sg)$ one has
\begin{equation}\label{dualpair}
 \|\Pi_j g\|_2^2=\frac{N_j}{j!}
   \sup_{\|P\|_{\HS}=1,\ \tf P=P}
         \big|\av{gP[(\sqrt n\theta)^j]}\big|^2 .
\end{equation}
With $g=f$ the supremum equals $M_j^2$ and applying $\Rad$ multiplies the squared norm by $\eta_j^2$. With $g=X_e f$ the same formula will give \eqref{dir}.
For $h=j-1$ define
\begin{align}
 D_j(x)&=\sum_{i=0}^h\binom hi\frac{h!}{i!} A_i
 x^{i+1-j+[2i(i-1)-j(j-2)]/n}
 \left(\frac{1-x^{1+4i/n}}{1+4i/n}\right)^{h-i}.\label{heat}
\end{align}
\begin{lemma}\label{heatlemma}
If $0<I_j\le\int_0^1 D_j(x)^{-1}\dd x$, then
\begin{equation}\label{heatprice}
         W_j\le a R_j,\qquad
 R_j=\frac{2\mathfrak C_j}{n^{j-2}(1+(j-2)/n)^2 I_j}.
\end{equation}
\end{lemma}
\begin{proof}
Take $P$ in the direction of the trace-free moment, omitting the trivial zero case. Let $P_i(\theta)$ be the squared norm after contracting $i$ slots of $P$ with $\theta$. Thus $P_0=1$, $\av{fP_i}\le n^{-i}A_i$ by summing over the free indices. The Laplacian of a square of a harmonic polynomial yields
\begin{equation*}
                 \lap P_i=2i^2P_{i-1}-\lambda_{2i}P_i .
\end{equation*}
Set $f_t=e^{t\lap}f$, $x=e^{-2nt}$, and use time $2nt$. For $n^i\av{f_tP_i}$ the forcing coefficient is $i^2$ and the decay rate is $\mu_i=i+2i(i-1)/n$. The contribution of initial index $i$ to index $h$ increases if subsequent rates $\mu_{i+k}$ are lowered to $\mu_i+k(1+4i/n)$. The comparison can be seen directly by variation of constants. In the time variable $\tau=2nt$ write $a_i(\tau)=n^i\av{f_tP_i}$. Then
\begin{equation*}
 a_i(\tau)=e^{-\mu_i\tau}a_i(0)+
        i^2\int_0^\tau e^{-\mu_i(\tau-v)}a_{i-1}(v)\dd v .
\end{equation*}
Every factor is nonnegative. For the term starting at index $i$ replace $\mu_{i+r}$ by the lower bound $\mu_i+r\delta_i$, where $\delta_i=1+4i/n$ and the difference is $2r(r-1)/n$. The convolution of the $h-i+1$ resulting exponentials equals
\begin{equation*}
 e^{-\mu_i\tau}\frac1{(h-i)!}
       \left(\frac{1-e^{-\delta_i\tau}}{\delta_i}\right)^{h-i}.
\end{equation*}
This follows by induction, integrating the last exponential factor. Multiplication by $\prod_{k=i+1}^h k^2=(h!/i!)^2$ accounts for the coefficient. Summing over the starting index gives
\begin{equation*}
 n^h\av{f_tP_h}\le\sum_{i=0}^h\binom hi\frac{h!}{i!}A_i
 x^{\mu_i}\left(\frac{1-x^{1+4i/n}}{1+4i/n}\right)^{h-i}.
\end{equation*}
For $p=P[\theta^j]$ use $|\gr p|^2\le j^2P_h$ and
\begin{equation*}
 \lambda_j^2 e^{-2\lambda_jt}n^{-j}M_j^2
 =|\av{\gr f_t\cdot\gr p}|^2
 \le\av{|\gr f_t|^2/f_t}\av{f_t|\gr p|^2}.
\end{equation*}
Let $S_j(x)$ denote the sum just bounding $n^h\av{f_tP_h}$. Dividing by the bound $j^2n^{-h}S_j(x)$ gives
\begin{equation*}
 \av{|\gr f_t|^2/f_t}\ge
   \frac{\lambda_j^2 M_j^2}{nj^2}\frac{x^{\lambda_j/n}}{S_j(x)} .
\end{equation*}
On the other hand differentiation, followed by integration by parts, gives
$-\partial_t\av{f_t\log f_t}=\av{|\gr f_t|^2/f_t}$. The positive initial density is bounded above and away from zero. Heat regularization converges to $f$ at zero and to its mean one at infinity, so integrating the equality gives $\av{f\log f}$ \cite{BGL}. Since $\dif t=-\dif x/(2nx)$ and $D_j(x)=x^{1-\lambda_j/n}S_j(x)$, we conclude that
\begin{equation*}
 a\ge\frac{\lambda_j^2 M_j^2}{2n^2 j^2}
             \int_0^1\frac{\dif x}{D_j(x)}.
\end{equation*}
Use $\lambda_j/(nj)=1+(j-2)/n$ to obtain \eqref{heatprice}.
\end{proof}

For odd $j=3,5$ use \eqref{preview} and the same tensor pairing to obtain
\begin{equation}\label{dir}
 d_j=\frac{(j\eta_{j-1})^2}{j!}\prod_{i=0}^{j-1}(1+2i/n)
 \sup_{e,P}|\E_* X_e P[X^j]|^2,\qquad X_e=e\cdot X ,
\end{equation}
for a single output degree. In fact, \eqref{preview} contributes $r/\sqrt n$ when expressed using $X_e=\sqrt n\theta_e$. The mean square of this radial factor is one. The supremum is at most $A_j$ by Cauchy--Schwarz. For $j=3$ the finite range uses the sharper joint test in Appendix~\ref{moments}.

\subsection{Two kernels for the entire tail}
Put $t=\theta\cdot\theta'$. For $k$ even, $k=6$ or $8$, set
\begin{equation*}
 D=(n-4)k\binom{k}{k/2}2^{-k},\qquad
 \mathcal T_i=\sup_{|v|=1}\E_*\frac{|\theta\cdot v|^i}{(1-(\theta\cdot v)^2)^{3/2}}.
\end{equation*}
\begin{lemma}\label{tail}
The odd block starting at $k-1$ has directional bound $d_{k-1}=D\mathcal T_{k-1}$. For $T>0$ put $\psi(x)=m(1+x)/x^2$ extended at zero, $u=\psi(T)$ and $p=-\psi'(T)$. Then
\begin{equation}\label{tailprice}
 n\sum_{j\ge k}(1+\lambda_j)\|z_j\|_2^2
 \le a R_{\ge k},\qquad
 R_{\ge k}=\frac{pnD\mathcal T_k+[u-(1+T)p]n(1+\lambda_k)\eta_k^2}{u^2}.
\end{equation}
\end{lemma}
\begin{proof}
\emph{Step 1. Recovering the two kernels.}
For a zonal kernel $B$ write $T_B g(\theta)=\int B(\theta\cdot\theta')g(\theta')\dd\sg(\theta')$. The kernel of $\Rad^2$ in Lemma~\ref{barrier} is $\chi_n(1-t^2)^{-1/2}$. For a function of $t$ the Laplacian is $(1-t^2)\partial_t^2-(n-1)t\partial_t$. Consequently
\begin{equation}\label{evenoddK}
 T_{K_e}=n(1-\lap)\Rad^2,\qquad
 K_e(t)=ntK_o(t),\qquad K_o(t)=\frac{(n-4)\chi_n t}{(1-t^2)^{3/2}}.
\end{equation}
Here $K_e,K_o$ denote kernels only within this proof. To justify differentiation distributionally, remove caps of geodesic radius $\epsilon$ around both poles. The kernel of $\Rad^2$ is $O(\epsilon^{-1})$ there and its normal derivative is $O(\epsilon^{-2})$. Boundary area is $O(\epsilon^{n-2})$. All boundary terms vanish as $\epsilon\downarrow0$ since $n>4$. This also proves local integrability of the differentiated kernel.

Write $m_j$ for the multiplier of $T_{K_o}$ on odd degree $j$. To identify it take any even spherical polynomial $g$, set $w=\Rad g$ and retain the constant in the field $r(w\theta-\gr w)$. The calculation of \eqref{preview} now holds from degree one. Since $\sum_i X_i(\theta)X_i(\theta')=nt$,
\begin{align*}
 \sum_{j\ {\rm odd}}m_j\sum_i\|\Pi_j(X_i g)\|_2^2
  &=\sum_i\ip{X_i g}{T_{K_o}(X_i g)}
   =n\ip{g}{(1-\lap)\Rad^2g}\\
  &=n\av{w^2+|\gr w|^2}
   =\sum_{j\ {\rm odd}}(j\eta_{j-1})^2
                \sum_i\|\Pi_j(X_i g)\|_2^2 .
\end{align*}
Taking $g=1$ gives $m_1=1$. If $g$ is a nonzero harmonic of even degree $i$, only $i-1$ and $i+1$ occur. The lower coefficient is known by induction, while the summed squared norm of the upper projections is $n(n+i-2)\|g\|_2^2/(n+2i-2)>0$. Thus $m_j=(j\eta_{j-1})^2$ for every odd $j$.

\emph{Step 2. Powers and spectral projections.}
For a nonnegative integer $d$, $t^d$ defines a positive semidefinite kernel since its quadratic form on $g$ is the squared norm of $\int \theta^{\otimes d}g(\theta)\dd\sg(\theta)$. It annihilates harmonics above degree $d$. This elementary fact is the part of the positive definite kernel theory of Schoenberg \cite{Schoenberg} needed here. Positive expansions also underlie the spherical bounds of Delsarte, Goethals and Seidel \cite{DGS} and Cohn and Kumar \cite{CK}. Here the kernel acts on a continuous density, and the main point is to retain its high multipliers while decreasing its row integrals.

Put $a_j=j\binom{j}{j/2}2^{-j}$ for even $j\ge2$. The binomial expansion gives
\begin{equation*}
 K_o(t)=(n-4)\chi_n\sum_{j\ge2,\ j\ {\rm even}}a_j t^{j-1},
 \qquad a_{j+2}/a_j=1+1/j.
\end{equation*}
Let $B_o$ be the same series starting at $j=k$ and $B_e(t)=ntB_o(t)$. If $Q_o,Q_e$ denote the odd and even operators in \eqref{evenoddK} restricted to degrees $\ge k-1$ and $\ge k$, respectively, then
\begin{equation}\label{orderK}
             0\preceq Q_o\preceq T_{B_o},\qquad
             0\preceq Q_e\preceq T_{B_e}.
\end{equation}
Indeed the high multipliers are unchanged, while the remaining low multipliers are nonnegative. Passage from the finite sums follows by domination by integrable absolute kernels. The coefficient ratios after extraction of $a_k$ are bounded by those of $(1-t^2)^{-3/2}$. With $\chi_n\le1$ by log convexity of the gamma function this gives
\begin{equation*}
 |B_o(t)|\le D|t|^{k-1}(1-t^2)^{-3/2},\qquad
 |B_e(t)|\le nD|t|^k(1-t^2)^{-3/2}.
\end{equation*}
The order in \eqref{orderK} is quadratic form order. Absolute values are taken only in this last row estimate.

\emph{Step 3. Testing in a fixed direction.}
Write $\dif\mu=f\dif\sg$. For either kernel $B$ and any $g\in L^2(\mu)$, symmetry and $2|g(u)g(v)|\le |g(u)|^2+|g(v)|^2$ imply
\begin{equation}\label{schur}
 |\ip{fg}{T_B(fg)}|\le
 \sup_u\int |B(u\cdot v)|\dd\mu(v)\int |g|^2\dd\mu .
\end{equation}
Using \eqref{preview}, the squared norm in direction $e$ of the whole odd block equals $\ip{fX_e}{Q_o(fX_e)}$. By \eqref{orderK}, \eqref{schur} and $\int X_e^2\dd\mu=1$, this is at most $D\mathcal T_{k-1}$. In the even case the same argument gives
$\|\sqrt f Q_e\sqrt f\|_{\op}\le nD\mathcal T_k$, where a function between operators denotes multiplication by that function.

\emph{Step 4. Recovering a factor of entropy.}
Put $Q=Q_e$. Its unweighted norm is $n(1+\lambda_k)\eta_k^2$. Indeed the ratio of consecutive even multipliers is
\begin{equation*}
 \frac{1+\lambda_{j+2}}{1+\lambda_j}
             \frac{(j+1)^2}{(n+j-1)^2}\le1.
\end{equation*}
For example, use $(1+\lambda_{j+2})/(1+\lambda_j)\le((j+2)/j)^2$ and $(j+2)(j+1)\le j(n+j-1)$ in our range.

Taylor's formula gives $\psi(x)=\int_0^1(1-s)/(1+sx)\dd s$. Cauchy--Schwarz applied with measure $(1-s)\dif s/(1+sx)$ to the function $s/(1+sx)$ gives $2(\psi')^2\le\psi\psi''$. Thus $1/\psi$ is concave. Its tangent at $T$ gives
\begin{equation}\label{psitang}
 \frac1{\psi(f-1)}\le\frac{u-(1+T)p+pf}{u^2}.
\end{equation}
Here $p\ge0$ and $u-(1+T)p=\int_0^1(1-s)^2/(1+sT)^2\dd s>0$.
For $\|g\|_2=1$, weighted Cauchy--Schwarz now gives
\begin{align*}
 |\ip{f-1}{Q^{1/2}g}|^2
  &\le\av{m(f)}\av{|Q^{1/2}g|^2/\psi(f-1)}\\
  &\le\frac{a}{u^2}
       \left([u-(1+T)p]\|Q\|_{\op}
                 +p\|Q^{1/2}fQ^{1/2}\|_{\op}\right).
\end{align*}
We used $\av{m(f)}=\av{f\log f}\le a$. The second norm equals $\|\sqrt f Q\sqrt f\|_{\op}$ by applying $\|A^\ast A\|=\|AA^\ast\|$ to $A=\sqrt f Q^{1/2}$. Taking the supremum in $g$ yields $\ip{f}{Qf}$ because $Q1=0$. This is the left side of \eqref{tailprice}, proving the claim.
\end{proof}

\section{The finite range of the harmonic estimate}\label{finitehigh}
We now specify the order of the estimates. This matters because the angular fourth moment is used twice. Obtain $A_2,A_3$ from Appendix~\ref{moments}. Apply Lemma~\ref{heatlemma} at degree four to get
\begin{equation*}
                    M_4^2\le a_* R_4 n^2/\mathfrak C_4.
\end{equation*}
Use this bound in the angular recursion for $A_4$, then find $A_5$ and apply the heat estimate at degree six. For both heat integrals divide $[0,1]$ into $480$ equal intervals. Discard the first interval and bound each factor of each summand in \eqref{heat} by the larger endpoint value on the other intervals. The reciprocal of the resulting sum is a lower bound for the integrand.

Take $k=8$, $T=e^{15}$ in Lemma~\ref{tail}, using the row integrals of Appendix~\ref{rows}. Let $u_j=n(1+\lambda_j)R_j/\lambda_j^2$ for $j=4,6$. The three blocks have bounds
\begin{align*}
 e_3&=(1-p_4)u_4,\qquad e_5=p_4u_4+(1-p_6)u_6,\qquad
 e_7=p_6u_6+R_{\ge8},\\
 U_0&=\frac{z_+^2+2z_++3}{2n}
 \left(\frac{n^2 R_4}{\lambda_4^2}+
 \frac{n^2 R_6}{\lambda_6^2}+\frac{nR_{\ge8}}{1+\lambda_8}\right).
\end{align*}
Indeed $z^4-1-4(z-1)=(z-1)^2(z^2+2z+3)$ and $\av z=1$. Use \eqref{dir} and Lemma~\ref{tail} for the directional bounds.

\begin{proof}[Proof of Proposition~\ref{harmest}]
For each $n$ the finite verification selects $r_*$ in $1.78,1.79,\ldots,6$ satisfying \eqref{barrierineq}. It selects $\lambda=i/200$, $12\le i\le109$, to apply Proposition~\ref{fieldprop} at $t=1$. To bound $F_\lambda$, test the right endpoint and, when $d_*<1/8$, the local maximum $2/(1+\sqrt{1-8d_*})$. Including this point even when outside the interval gives an upper bound. The resulting absolute bounds are displayed rounded upwards.
\begin{center}
\begin{tabular}{c*{6}{c}}\toprule
$n$&47&48&49&50&51&52\\\midrule
$r_*$&2.49&2.58&2.53&2.48&2.58&2.73\\
$200\lambda$&30&35&42&48&51&52\\
Upper bound for $b$&3.146&3.102&2.661&2.367&2.544&2.956\\\bottomrule
\end{tabular}
\end{center}
For $53\le n\le474$ the verified test is $C_\lambda(r_*)/\lambda<L_n^{\rm ent}-.12$. For example, at $n=53$ the two quantities $C_\lambda/\lambda$ and $L_n^{\rm ent}$ are approximately $2.09916$ and $2.25405$. The strict inequalities used in the proof are checked before rounding.
\end{proof}

\section{Contraction on the full half-line}\label{large}
We give the proof of Theorem~\ref{contraction}. Only two output blocks are needed. Write $s=n/475\ge1$. All numerical comparisons at the left endpoint in this section are included in the verification.

\subsection{Position and moments}
For $s_-=.548$, $s_+=1.40$ the chord bound gives $\Delta_+/n<.060$ and $v\le5.46/n$. Indeed $nv\le8[1+(1-s_-)(s_+-1)]-4$ by the formula for $\xi$. To check the subtraction of four, put $C=8[1+(1-s_-)(s_+-1)]$. The variance bound is $(C-n\xi)/(1+\xi)$ for $nv$. This is at most $C-4$ because $(n+C-4)\xi\ge(n+1)\xi>4$.

Start with $L=e^{-.25}$ and use $u=.70$ in \eqref{bplus}. This gives $b_*\le1+3.66/n$ since the exponential error multiplied by $n$ decreases. Hence $\Delta\le3.66$ and $L=.821$ is admissible. One may use $t=\sqrt{5v}$ in the covariance estimate by Cauchy--Schwarz and the fourth moment bound six for a standardized even log-concave marginal. The latter follows from comparison with a double exponential of equal variance, as in Appendix~\ref{rows}. Both strict tests \eqref{inward} now follow at $475$ and improve with $n$. This completes the proof of Lemma~\ref{angpos} in this case. In the estimates below use
\begin{equation*}
 z_+\le2.37,\qquad \alpha=1.40,\qquad D=2(1.40)\sqrt{3.66}.
\end{equation*}
The last bound follows by summing $\ell(x)\ge(x-1)^2/(2\alpha^2)$ over the spectrum of $S$.

Use \eqref{quadstart} with $l=L$ to obtain $A_2\le13$. Here and below $D$ in the moment estimates means the fixed upper bound on $\|S-I\|_{\HS}$ just obtained. In this substitution $H_2$ and $H_3$ are constant. Both $e_0$ and $Z_+$ are decreasing with $n$, because $v$ can be replaced by $5.46/n$ and $.8/L<1$. Thus the bound for $d_1^2$ decreases too, as does the last term in \eqref{quadstart}.

In \eqref{neumann} take $K_e=5.6s^{1/3}$. It is sufficient that
\begin{equation*}
 \frac{(3/n)K_e^3}{(1+3K_e/n)^2}>b_1^2 .
\end{equation*}
The numerator is constant and the denominator decreases. In particular this choice works on the entire half-line by the endpoint test. Also $K_o\le K_e+b_1\le6.61s^{1/3}$. Write $K'=6.61s^{1/3}$. For the odd recursion at $j=3$, $l=L$, $p=2$ we have
\begin{equation*}
 d'_3=\frac{4n}{(n-1)(n-3)L},\qquad
 B_3=\frac95\left(\frac5{28}\right)^3,\qquad
 \beta\ge1-(2.75)^2K'/n .
\end{equation*}
Discarding the positive $9c/n$ in the denominator, the following choice suffices in \eqref{recursion},
\begin{equation}\label{halfA}
 A_3=\frac{9K'(13+d'_3)/L^2+10^{-6}+(K'/n) B_3H_3}
              {1-(2.75)^2K'/n}.
\end{equation}
The numerator divided by $s^{1/3}$ decreases and the denominator is positive and increasing. Also $20n^5/(3^{n-3}L^n)$ decreases, since $5/n<\log(3L)$. The endpoint computation therefore permits $A_3=1500s^{1/3}$ throughout.

\subsection{Two energy bounds}
Use the coarser rates $\mu_i=i$ in the heat recursion, retaining the exact decay of $p$. Then $D_4(x)$ may be replaced by
\begin{equation*}
         (1500+9\cdot13+18+6)s^{1/3} x^{-3-8/n}.
\end{equation*}
Thus $I_4$ may be taken to be the reciprocal of the coefficient times $1/(4+8/n)$. Since
\begin{equation*}
 \mathfrak C_4=6(1+2/n)^2\prod_{i=0}^3(1+2i/n)/(1-1/n^2)^2
\end{equation*}
decreases, and $n(1+\lambda_4)/\lambda_4^2\le1/4$, equations \eqref{heatprice} and \eqref{dir} give
\begin{equation}\label{high4}
       u_4\le.092s^{-5/3},\qquad d_3\le.0103s^{-5/3}.
\end{equation}
For the scaling in \eqref{high4}, put $C=1500+9\cdot13+18+6$. Substitution gives the two scalar majorants
\begin{equation*}
 u_4\le\frac{2\mathfrak C_4 C s^{1/3}}{n^2}
      \frac{4+8/n}{4(1+2/n)^2},\qquad
 d_3\le\frac{3(1+2/n)(1+4/n)}{2(n-1)^2}\,1500s^{1/3}.
\end{equation*}
The last factor of the first bound is at most one. In the second bound $n^2/(n-1)^2$ decreases. This explains the factors discarded in the endpoint calculation.

For $q=|Y\cdot v|/\sqrt n$, $h^2=R^2-q^2$, the row integrand after the change of measure is $q^j R^{2-j}/(b_*h^3)$. Split at $h=x=.765$. On the upper part use $R\ge h$ and the exponential moment comparison of Appendix~\ref{rows}. On the lower part use $R^2\le n$ from the support bound there, and $\Prob(h<t)\le3nt^{n-1}/L^n$ by cylindrical volume. Integration gives, for $j=5,6$,
\begin{equation*}
 \mathcal T_j\le\frac{j!(.7/n)^{j/2}}{x^{j+1}}
       +\frac{3n^2(n-1)}{(n-4)x^4}(x/L)^n .
\end{equation*}
With $k=6$, $D\le1.875n$, $T=e^{14}$ in Lemma~\ref{tail}, this yields
\begin{equation}\label{high6}
 d_5\le.0455s^{-3/2},\qquad R_{\ge6}\le.49s^{-1}.
\end{equation}
To check the powers uniformly, write $D_6=1.875(n-4)$ for $D$ in Lemma~\ref{tail}. In $D_6\mathcal T_5$ the marginal term has order at most $n^{1-5/2}$ after replacing $D_6$ by $1.875n$. In $nD_6\mathcal T_6$ the corresponding power is $2-6/2=-1$. For the two cylindrical errors after multiplication by $s^{3/2}$ and $s$, respectively, the powers of $n$ are $9/2$ and $5$, apart from the decreasing factor $(n-1)/(n-4)$. Both resulting expressions decrease since $5+475\log(x/L)<0$. Finally
\begin{equation*}
 n(1+\lambda_6)\eta_6^2\le\frac{225n(1+\lambda_6)}{(n-1)^6}.
\end{equation*}
Multiplying by $n$ leaves a decreasing bound, as seen by writing it as $225(n/(n-1))^6(1+6n+24)/n^4$. The two weights in \eqref{tailprice} depend only on $T$. This proves the claimed continuation of the two endpoint tests.

\subsection{Completion of the contraction}
In the law of $Y_1$ the covariance equals $C_J$. For the uniform law on $J$, the support of every marginal lies in $[-2.37,2.37]$ and its density is even unimodal. Thus $s_1\le2.37\sqrt{(n+2)/3}\le30\sqrt s$. Choose $\lambda=.30$. By \eqref{high4}--\eqref{high6}, $d_*\le.025s^{-3/2}$. We have $F_\lambda(30\sqrt s)\le1.08$. On $(0,30]$ check the endpoint and the smaller stationary point for $d_*=.025$. For $30\le x\le30\sqrt s$ use
$\ell(x)/x\ge1-(1+\log30)/30>.025\cdot30\ge d_*x$.

All the degree-four input can be charged at $c_3$, since $c_3\ge c_5$. The remaining input is charged at $c_5$. Set $P=(2.37^2+2(2.37)+3)/[2(1+4(475+2))]$. The fourth power comparison used in Section~\ref{finitehigh} gives $U_0\le P(u_4+R_{\ge6})$. Consequently
\begin{equation*}
 \frac ba\le
 \frac{(P+1.08c_3)\,.092+(P+1.08c_5)\,.49}{.30s}
 <\frac{.70}s .
\end{equation*}
The case $a=0$ follows by linear invariance. This proves Theorem~\ref{contraction}.\qed

\appendix
\section{Three consequences of Gaussian transport}\label{transportproof}
We first establish Lemma~\ref{analytic}(T) and then prove Proposition~\ref{trans}. For a smooth target as in (T), let $X$ be standard Gaussian in $\R^d$, $T=\nabla\varphi$ the Brenier transport \cite{Brenier,GM} to $\xi$, $\tau=DT$ and $P=\tau(\nabla^2 V\circ T)\tau$. In an eigenbasis of $\tau$ write $x_i$ for its eigenvalues and $C_{ijk}$ for the components of the symmetric tensor $\nabla^3\varphi$. Divided differences are denoted by square brackets, with the derivative on the diagonal. For $G$ of class $C^1$ on a neighborhood of the spectral interval, we claim
\begin{equation}\label{tested}
 \E\tr[G(\tau)(I-P)]=
 \E\sum_{ijk}C_{ijk}^2\left(
 \frac{G(x_i)}{x_j x_k}+\frac{G[x_i,x_j]}{x_k}\right).
\end{equation}
\subsection{From the matrix equation to the test}
The Hessian metric in transport was studied by Kolesnikov \cite{Kolesnikov}. We use the Gaussian source identity of Kipp and Milman \cite[(2.6)--(2.9)]{KM}. With $\gamma_d$ the standard Gaussian and $g_d$ its density, the positive sign convention gives, for smooth $u,v$ with $v$ compactly supported,
\begin{equation*}
 \mathcal L u=-g_d^{-1}\mathrm{div}(g_d\tau^{-1}\nabla u),\qquad
 \E v\mathcal L u=\E\ip{\nabla v}{\tau^{-1}\nabla u}.
\end{equation*}
The logarithmic Jacobian equation is
$\log\det\tau=-|x|^2/2+V(T(x))+\mathrm{const}$. The divergence of the cofactor matrix of a Hessian is zero. Indeed, in the alternating determinant expansion terms with two differentiated indices cancel by the symmetry of the third derivatives. Consequently
$\mathrm{div}\,\tau^{-1}=-\tau^{-1}\nabla\log\det\tau$ and
\begin{equation*}
 \mathcal L u=-\tr(\tau^{-1}\nabla^2u)+(\nabla V\circ T)\cdot\nabla u.
\end{equation*}
Differentiating the logarithmic equation in coordinates $i,j$ and using $\partial_{ij}\tau_{kl}=\partial_{kl}\tau_{ij}$ yields
\begin{equation*}
 I-P=\mathcal L\tau+Q,\qquad
 Q_{ij}=\tr(\tau^{-1}\partial_i\tau\,\tau^{-1}\partial_j\tau).
\end{equation*}
By the two Caffarelli bounds \cite{Caff,KM}, the spectrum of $\tau$ lies in $[\beta^{-1/2},\alpha^{-1/2}]$. Kipp and Milman \cite[Appendix A.1]{KM} prove that $\E\tr Q<\infty$, hence $\nabla\tau\in L^2(\gamma_d)$.

First take $G$ polynomial and test the matrix identity against $\eta_R^2G(\tau)$, where $0\le\eta_R\le1$ is smooth, equals one on the ball of radius $R$, vanishes outside the ball of radius $2R$ and satisfies $|\nabla\eta_R|\le 2/R$. The term in which the derivative falls on the cutoff is bounded in absolute value by
\begin{equation*}
 C R^{-1}\|\nabla\tau\|_{L^2(\gamma_d)}\gamma_d(|x|>R)^{1/2}.
\end{equation*}
The remaining integrands are bounded by $C(1+|\nabla\tau|^2)$. Letting $R$ tend to infinity therefore gives
\begin{equation*}
 \E\tr[G(\tau)(I-P)]
 =\E\tr[G(\tau)Q]
 +\E\sum_{i,j}\ip{\nabla(G(\tau))_{ij}}{\tau^{-1}\nabla\tau_{ij}}.
\end{equation*}
In a fixed orthonormal basis diagonalizing $\tau$ at the point of evaluation, the product rule for matrix powers gives
$[\partial_k G(\tau)]_{ij}=G[x_i,x_j]C_{ijk}$.
By symmetry of $C_{ijk}$, the trace against $Q$ yields the first summand of \eqref{tested} and the gradient pairing yields the second. No eigenvector field is differentiated.

For general $G$, approximate $G'$ uniformly on the spectral interval by polynomials and integrate, matching $G$ at the left endpoint. The resulting polynomials and their divided differences converge uniformly to $G$ and its divided differences, including on the diagonal. The same integrable bound permits passage to the limit in \eqref{tested}. This proves (T).

\subsection{A weighted inequality}
Let $w$ be continuous, nonnegative and nondecreasing, and set $F(x)=\int_0^x w(t)^2\dd t$, $G(x)=F(x)/x$, $H'(x)=w(x)/x$, $H(1)=0$. Then
\begin{equation}\label{weighted}
 2\E\|H(\tau)-\E H(\tau)\|_{\HS}^2
 \le\E\tr[G(\tau)(I-P)]\le\E\tr G(\tau).
\end{equation}
For the first inequality symmetrize the indices in \eqref{tested} and multiply by $xyz$ for a triple of eigenvalues. Cancelling common averaging factors, one needs
\begin{equation*}
 \frac12\sum_{\rm cyc}(F(x)+F(y)+2xyG[x,y])
 =\sum_{\rm cyc}\frac{x+y}2 F[x,y]\ge
 \sum_{\rm cyc}zF[x,y]\ge xyz\sum_{\rm cyc}H[x,y]^2.
\end{equation*}
For $x\ge y\ge z$, convexity gives $F[x,y]\ge F[x,z]\ge F[y,z]$. Pairing in reverse order minimizes the sum. The last inequality is integral Cauchy--Schwarz for $w(t)/t$.
Explicitly for $x>y$,
\begin{equation*}
 H[x,y]^2\le \frac{1}{x-y}\int_y^x w(t)^2\dd t\,
                    \frac{1}{x-y}\int_y^x t^{-2}\dd t
             =\frac{F[x,y]}{xy}.
\end{equation*}
For the rearrangement step the left coefficient vector consists of the averages of the two assignments other than the oppositely ordered one. This also gives the statement when two of the eigenvalues coincide, by continuity. Thus the right side of \eqref{tested} controls $\E|\nabla H(\tau)|^2$. Apply the Gaussian spectral gap two for even functions, since $T$ is odd. The upper bound uses $P\succeq0$.

\subsection{Choice of a linear image}
When $H$ is concave, strictly increasing, unbounded at both ends of its range and of positive limiting slope at infinity, one can arrange $\E H(\tau)=0$. For completeness, vary the target by $D$ on the matrix interval $\delta I\preceq D\preceq BI$. For $D_\#\xi$ the derivative satisfies $\delta I/\sqrt\beta\preceq\tau_D\preceq BI/\sqrt\alpha$ by the two contraction bounds. The map $D\mapsto J(D)=\E H(\tau_D)$ is continuous. Here is the continuity argument. If $D_j\to D$, couple the target measures using the same random vector of law $\xi$. They converge in quadratic Wasserstein distance. Stability of optimal plans \cite[Theorem 5.20]{Villani} and uniqueness for the Gaussian source imply convergence in measure of the convex-gradient maps. The uniform Lipschitz bound and oddness give $L^2$ convergence of the maps. Integration by parts against smooth compactly supported tests and uniform boundedness then give weak $L^2(\gamma_d)$ convergence $\tau_{D_j}\rightharpoonup\tau_D$. The entropy identity
\begin{equation*}
 \E\log\det\tau_{D_j}=h(\xi)+\log\det D_j-h_G
\end{equation*}
gives convergence of the expected logarithmic determinants. For matrices $A,C$ in the common spectral interval with upper endpoint $M$, the second derivative along the segment implies
\begin{equation*}
 \log\det C\le\log\det A+\tr(A^{-1}(C-A))
                           -\|C-A\|_{\HS}^2/(2M^2).
\end{equation*}
Take $A=\tau_D$, $C=\tau_{D_j}$ and integrate. The linear term tends to zero by weak convergence. Thus convergence is strong, and continuous functional calculus on this compact interval gives continuity of $J$.

In a unit $\delta$-eigendirection $e$, Gaussian integration by parts gives $\E(\tau_D)_{ee}\le\delta\sqrt{(\Cov\xi)_{ee}}$. In a $B$-eigendirection Gaussian Poincar\'e gives $B^2(\Cov\xi)_{ee}\le (B/\sqrt\alpha)\E(\tau_D)_{ee}$. Jensen gives $J(D)_{ee}<0$ at the lower endpoint for small $\delta$. At the upper endpoint use a positive-slope affine lower bound for $H$ on $[\delta/\sqrt\beta,\infty)$ to get $J(D)_{ee}>0$ for large $B$. Project $D-J(D)$ orthogonally onto the interval. At a fixed point given by Brouwer's theorem the characterization of a nearest point gives $\tr[J(D)(E-D)]\ge0$ for every matrix $E$ in the interval. If $De=\delta e$, take $E=D+\epsilon ee^\T$. If $De=Be$, take $E=D-\epsilon ee^\T$. In either case the displayed sign contradicts the corresponding strict directional inequality for sufficiently small $\epsilon>0$. Thus the fixed point is interior and $J(D)=0$. This proof also works for $H=x-1$, where only $H(0)<0$ is needed at the lower end. Write $D=B_t^{-1}$ when using the position in Proposition~\ref{fieldprop}.

In a basis diagonalizing $\E\tau$, let $m_i$ be its eigenvalues and $v_i$ the squared $L^2$ deviations of its columns. Concavity implies $m_i\ge1$. Indeed $\E\ip{e_i}{H(\tau)e_i}=0\le H(m_i)$ by scalar Jensen applied to the averaged spectral measure in that direction. Gaussian integration by parts gives the degree-one part of $T_i$ as $m_iX_i$. The remaining part is odd and orthogonal to all linear functions. Its squared $L^2$ norm is at most one third of its Dirichlet integral, which equals $v_i$ by symmetry of the Jacobian. Hence $\E T_i^2\le m_i^2+v_i/3$, and Hadamard's inequality gives
\begin{equation}\label{columns}
 \tfrac12\log\det\Cov\xi\le\sum_i\tfrac12\log(m_i^2+v_i/3).
\end{equation}
Each summand is bounded by $m_i-1+v_i/6\le(m_i^2+v_i-1)/6+2(m_i-1)/3$. Thus
\begin{equation}\label{baseB}
 \Ax(\xi)\le\E\tr B_0(\tau),\qquad
 B_0(x)=(x^2-1)/6+2(x-1)/3-\log x.
\end{equation}

\subsection{The bound for the derivative}
In the position $\E\tau=I$ apply \eqref{weighted} with $w=(x-1)_+$, $H=\ell(x)\one_{x>1}$ and $G=(x-1)_+^3/(3x)$. For $W=I+3(\tau-I)/4$ and $Y=H(\tau)-7(\tau-I)/25$, the matrix Cauchy inequality gives
$\|\E H(\tau)\|_{\HS}^2\le\E\tr(YW^{-1}Y)$, by taking the Schur complement after averaging the positive block matrix with blocks $W,Y,Y,YW^{-1}Y$. For $t=x-1$ the required scalar inequality is
\begin{equation*}
 \frac{16}5\ell(x)+6\left[H(x)^2-
 \frac{(H(x)-7t/25)^2}{1+3t/4}-G(x)/2\right]\ge t^2 .
\end{equation*}
For $t\le0$ use $\ell(1+t)\ge t^2/[2(1+2t/3)]$ by Jensen in the integral remainder. Clearing denominators leaves $972-3977t-3750t^2>0$. For $t\ge0$ the left side increases with $\ell$ and one uses
\begin{equation*}
 \ell(1+t)\ge \frac{4t^3/15+t^2/2}{3t^2/10+6t/5+1}.
\end{equation*}
The derivative of the difference is $t^5/[(1+t)(3t^2+12t+10)^2]$. After removing positive factors and $t^2$, the remaining coefficients in increasing order are
\begin{equation*}
 97200,\ 377980,\ -59432,\ -483078,\ 178482,\ 458223,\ 138750.
\end{equation*}
The Bernstein coefficients on $[0,1]$ and coefficients in powers of $t-1$ are positive. Sum over eigenvalues and apply \eqref{weighted} to obtain \eqref{lineartau}.

In detail, the expected trace in square brackets is at most
\begin{equation*}
 \E\|H(\tau)\|_{\HS}^2-\|\E H(\tau)\|_{\HS}^2
                              -\tfrac12\E\tr G(\tau)\le0.
\end{equation*}
The first inequality uses the Schur complement above. The subtracted linear function of $\tau-I$ changes the pointwise scalar comparison but has expectation zero. This is why \eqref{lineartau} has no additive dimensional error.

\subsection{Curvature and entropy}
We have $\Jx=-\E\log\det P$ by change of variables. The logarithmic determinant bound at the identity, applied to $G^{1/2}PG^{1/2}$, and \eqref{weighted} in the position $\E H(\tau)=0$ imply
\begin{equation*}
 \Jx\ge\E\tr[2H^2-G+1+\log G](\tau).
\end{equation*}
To check this implication, put $M=G(\tau)^{1/2}P G(\tau)^{1/2}$, for which $\log\det M\le\tr M-d$. Thus
\begin{equation*}
 -\log\det P\ge \tr[G(\tau)(I-P)]
                 +\tr[I-G(\tau)+\log G(\tau)].
\end{equation*}
The first trace has expectation at least $2\E\tr H(\tau)^2$ in this position. The weights below have strictly positive $G$, so no limiting convention for the logarithm is needed.

Use the continuous weight $w=w_0/\sqrt N$ with
\begin{equation*}
 w_0(x)=
 \begin{cases}2.68+5.03x&x\le.45,\\3.2335+3.8x&x\ge.45,\end{cases}
 \qquad N=\int_0^1 w_0^2=\frac{3198570379}{120000000}.
\end{equation*}
Both intercepts are positive, giving the required concavity. The scalar difference $D=2H^2-G+1+\log G-5B_0$ is nonnegative. Here are details of the certificate. Below $10^{-5}$ the derivative is negative by
\begin{equation*}
 xD'\le 4(2.68)\sqrt N H(10^{-5})/N+w_0(10^{-5})^2/2.68^2+5<0 .
\end{equation*}
On $[10^{-5},.45]$ and $[.45,.90]$ enclose $D$ from its midpoint and $xD'$ on each subinterval. Above $.90$ set $V=NxG$, $W=3NxVw_0$ and
\begin{equation*}
 F=3(xV'-V)(Nx-V)-5(x^2+2x-3)NxV .
\end{equation*}
Then $xD'/w_0=4H/\sqrt N+F/W$. Its derivative has the sign of
$4w_0W^2/N+x(F'W-FW')$, whose coefficients in powers of $x-.90$ are positive. Since $D(1)=D'(1)=0$ this completes the comparison. Apply \eqref{baseB}. For the indicated squared gauges, convolve the potential with an even approximate identity. The Hessian is bounded above and below uniformly off the origin by homogeneity and positive curvature. The gradient is Lipschitz across zero, so the distributional bounds persist. Almost everywhere convergence and dominated convergence give the result.

For the absolute entropy bound linearly interpolate the following weight and continue its last segment.
\begin{center}\small
\begin{tabular}{c*{5}{c}}\toprule
$x$&0&.08&.25&.5&.8\\
$w$&.254248&.365123&.476913&.600668&.729678\\\midrule
$x$&1&1.5&2&3&4\\
$w$&.811045&1.009007&1.199330&1.745&2.205\\\bottomrule
\end{tabular}
\end{center}
Put $C=.1389$, $d_0=.5848$, $\eta=.012247$. For $m\ge1$, $v\ge0$,
\begin{equation*}
 \tfrac12\log(m^2+v/3)\le C(m^2+v-1)+d_0(m-1)+.00783 .
\end{equation*}
Indeed maximize the difference first at $v=3((6C)^{-1}-m^2)_+$. The result is convex up to $(6C)^{-1/2}$ and has its subsequent maximum at $(\sqrt{d_0^2+8C}-d_0)/(4C)$. Check this point and $1$. The remaining scalar test is
\begin{equation*}
 J(x)=C(x^2-1)+d_0(x-1)-\log x-H(x)^2+G(x)/2-\eta H(x)<.1815 .
\end{equation*}
On a piece $w=a+bx$ one has $H=g+a\log x+bx$ and $G=a^2+abx+b^2x^2/3+k/x$ by continuity. The expression
\begin{equation*}
 xJ'=2Cx^2+d_0x-1-(2H+\eta)w+(w^2-G)/2
\end{equation*}
is positive below $10^{-6}$. For $x\ge100$, $2g+\eta+2a\log100>0$ and $J'/x\le2C-5b^2/3+(d_0+ab/2)/100+|k|/(2\cdot100^3)<0$. The bounded pieces are checked by subdivision. Finally $\sum_i(m_i^2+v_i)=\E\tr\tau^2$ and $\sum_i m_i=\E\tr\tau$. By \eqref{columns},
\begin{equation*}
 \Ax(\xi)\le .00783d+\E\tr\left[J(\tau)+H(\tau)^2-
                          G(\tau)/2+\eta H(\tau)\right].
\end{equation*}
The last three terms together have nonpositive expected trace by \eqref{weighted} and the normalization of $H$. Thus $\Ax\le(.1815+.00783)d$. For a general even log-concave density approximate its convex extended potential by quadratic infimal convolution followed by smooth even mollification and addition of a vanishing quadratic. A common lower bound of the form $c|x|-C$ persists for all sufficiently close approximations, giving convergence of entropy and second moments. This completes Proposition~\ref{trans}.

\section{Angular moments and one directional refinement}\label{moments}
We use $Y,R,X,S,L,D,v,\alpha$ from Section~\ref{position}, with $D$ an upper bound on $\|S-I\|_{\HS}$. All estimates for tensor polynomials are uniform over symmetric trace-free tensors $P$ of norm one. The same bounds apply to sums of squared slices when the sum of their squared tensor norms is one.

\subsection{Ordinary moments}
Write $\E P[Y^j]^2\le H_j$. With $m_0=\sqrt{nH_3}$ we may take
\begin{align*}
 H_1&=\alpha,\quad H_2=8\alpha^2+D^2,\quad
 H_3=(33\alpha^{3/2}+3D\sqrt\alpha)^2,\\
 H_4&=(L_4\alpha^2+6D\sqrt8\,\alpha)^2+m_0^2,\\
 H_5&=(L_5\alpha^{5/2}+330D\alpha^{3/2}+5m_0\sqrt\alpha)^2.
\end{align*}
Apply (P) to $Z=S^{-1/2}Y$, which is isotropic and log-concave. The matrix $S$ is positive definite because $K$ has interior. The generating function gives $\mathcal P_j(Y)=(S^{1/2})^{\otimes j}\mathcal P_j(Z)$, where each Appell tensor is taken with respect to its own law. Consequently
\begin{equation*}
 \|\ip{\mathcal P_j(Y)}{U}\|_2\le L_j\alpha^{j/2}\|U\|_{\HS}
 \qquad(3\le j\le5).
\end{equation*}
For $j=2$ the corresponding factor is $\sqrt8\,\alpha$ by (Q), and for $j=1$ it is $\sqrt\alpha$ by covariance. We apply these bounds to the uniform vector $Y$ before passing to the angular variable $X=Y/R$.

Multiplying the generating function by the moment generating function gives
\begin{equation*}
 Y^{\otimes j}=\sum_{i=0}^j\binom ji
 \sym\bigl(\mathcal P_{j-i}(Y)\otimes\E Y^{\otimes i}\bigr),
\end{equation*}
where $\sym$ denotes symmetrization by averaging. Odd moments vanish. In a contraction against $P$, the second moment can be replaced by $S-I$, at a cost of at most $D$ in Hilbert--Schmidt norm. For any unit trace-free symmetric fourth-order tensor $U$,
\begin{equation*}
 |\E U[Y^4]|\le
 \bigl(\E|U[Y^3,\cdot]|^2\bigr)^{1/2}(\E|Y|^2)^{1/2}
 \le\sqrt{nH_3}=m_0.
\end{equation*}
Here each cubic slice is trace-free and the squared slice norms sum to one.

Writing $\mathcal P_i$ for the Appell tensors of $Y$, the order-five identity after contraction is
\begin{equation*}
 P[Y^5]=P:\mathcal P_5+
  10P:((S-I)\otimes\mathcal P_3)
  +5P:(\E Y^{\otimes4}\otimes Y).
\end{equation*}
Here $:$ means full contraction and symmetrizing the products has no effect against $P$. The tensor $v$ obtained by contracting four slots of $P$ against $\E Y^{\otimes4}$ satisfies $|v|\le m_0$. Indeed, contracting the remaining slot against any unit vector gives a trace-free fourth-order test of norm at most one. Thus the last summand has $L^2$ norm at most $5\sqrt\alpha\,m_0$. At order four the term involving $\E Y^{\otimes4}$ is constant and the other two terms are centered. This gives the sum of squares in $H_4$. The coefficient $330$ in $H_5$ is $10L_3$.

\subsection{The quadratic starting point}

The following integral estimate will be used several times. For every nonnegative function $F$ of radius and direction,
\begin{equation}\label{ballmaj}
 \E_*F(R,\theta)\le
 \frac{n}{b_*L^n}\left(\frac n{n+2}\right)^{n/2}
     \int_0^\infty r^{n-2}\av{F(r,\cdot)}\dd r .
\end{equation}
This follows by integrating the uniform density on $\sqrt{n+2}\,K$ in polar coordinates, replacing the indicator of that set by one and multiplying by $1/(b_*r)$. For $\E$ in place of $\E_*$ the corresponding volume bound has power $n-1$ and no factor $1/b_*$. We use this comparison only for errors supported at small radii. It permits spherical cancellation inside a positive upper bound even when the original conditional angular law at a fixed radius is unknown.

Let $\Omega=e^{1.5(1-R^2)}$, $W=e^{3(1-R)}$, $b_1=1.000001$. The laws tilted by $\Omega$ and by $W$ are both even and log-concave. Their covariance matrices are bounded by $b_1 I$. Indeed $\Omega\le W\le R^{-3}$ and $\Omega\ge R^{-1}+1-R^2$ for $R\ge.61$, as follows by logarithmic differentiation where the right side is positive. The omitted part costs at most $2n(.61/L)^n/[.61(n-1)]<10^{-6}$ by full ball integration. For either $W'=W$ or $\Omega$, it follows from $\E R^{-3}YY^\T=b_* I$ that
\begin{equation*}
 \Cov_{W'}Y\preceq\frac{b_*}{\E W'}I,\qquad
 \E W'\ge\E\Omega\ge\max(1,b_*-10^{-6}).
\end{equation*}
The first lower bound is Jensen and the second uses $\E(1-Q)=0$. In particular $b_*/\E W'\le b_1$. We will also use $\E\Omega\le1+(e^{1.5}-2.5)v$ by the second order remainder at $R^2=1$.

Put $Z'=\E W$. For $R\ge.8$ use
\begin{equation*}
 W-1-1.5(1-R^2)\le2.4(1-R^2)^2,\qquad
 (W-R^{-3})^2/(W+.002)\le.1(1-R^2)^2 .
\end{equation*}
These inequalities follow by the interval tests in \file{Tilt.py} on $[.8,8]$ and by direct domination above $8$. Below $.8$ integrate $e^3$ and $R^{-6}$, respectively. Hence
\begin{equation*}
 1\le Z'\le Z_+=1+2.4v+e^3(.8/L)^n,\quad
 \E\frac{(W-R^{-3})^2}{W+.002}\le e_0=\frac{n(.8/L)^n}{(n-6)(.8)^6}+.1v.
\end{equation*}
Let $d'=\|\tf\E WYY^\T\|_{\HS}$. Test in the direction of this trace-free matrix and subtract $R^{-3}$. Cauchy--Schwarz with the preceding weight and \eqref{qv} give
\begin{equation*}
 (d')^2\le e_0[8Z_+ b_1^2+(d')^2+.002H_2],\qquad
 d_1^2:=\frac{e_0(8Z_+ b_1^2+.002H_2)}{1-e_0}\ge(d')^2 .
\end{equation*}
To justify the first inequality, choose a unit trace-free matrix $P$ with $\E W P[Y^2]=d'$ if $d'>0$. As $\E R^{-3}P[Y^2]=0$,
\begin{align*}
 (d')^2
 &\le \E\frac{(W-R^{-3})^2}{W+.002}\,\E[(W+.002)P[Y^2]^2],\\
 \E W P[Y^2]^2
 &=Z'\Var_W(P[Y^2])+(d')^2/Z'
 \le 8Z' b_1^2+(d')^2/Z' .
\end{align*}
The zero case is immediate. For any other unit trace-free test the same second moment estimate holds with equality in the mean term replaced by an upper bound. With $e_0<1$ we can now solve for $d'$. For $l=Le^{u/n}<1$ a valid angular bound is
\begin{equation}\label{quadstart}
 A_2=l^{-5}e^{3(l-1)}[b_1(8b_1^2+d_1^2)+.002H_2]
             +\frac{10e^{-1+1/n+u}}{(n-1)l}.
\end{equation}
In fact $R^{-5}\le l^{-5}e^{3(l-1)}(W+.002)$ above $l$, by monotonicity up to one and the scalar check of $R^{-5}\le W+.002$ thereafter. Indeed the quantity to estimate is $b_*^{-1}\E R^{-5}P[Y^2]^2$. For the variance term after dividing by $b_*$ use $(Z'/b_*)\|\Cov_W(Y)\|^2\le b_*/Z'\le b_1$. Below $l$ bound the missing fraction by $1-(R/l)^5e^{3(l-R)}\le5(1-R/l)$. Integrate in the full ball using $\av{P[(\sqrt n\theta)^2]^2}\le2$ and $(n/(n+2))^{n/2}\le e^{-1+1/n}$ to get the last term. In more detail, after writing $P[Y^2]^2=R^4 P[X^2]^2$, the omitted contribution is bounded by
\begin{equation*}
 \frac{10n e^{-1+1/n}}{L^n}
 \int_0^l r^{n-2}(1-r/l)\dd r
   =\frac{10e^{-1+1/n+u}}{(n-1)l}.
\end{equation*}
In the finite range minimize over admissible $u=0,.5,\ldots,2.5$.

\subsection{Even and odd Neumann estimates}
The tilt by $\Omega$ has a quadratic potential on a convex domain. This gives two different estimates according to the parity of a test. We take a Poincar\'e constant to multiply the Dirichlet integral in the variance inequality.

\begin{lemma}[Parity and the Neumann problem]\label{parity}
Let the probability on a bounded symmetric convex domain have density proportional to $e^{-\alpha_0|y|^2/2}$ with $\alpha_0>0$. Assume its covariance $\Sigma$ satisfies $\Sigma\preceq b_1I$, where $b_1\ge1$ and $\alpha_0 b_1<1$. Valid constants for even and odd functions, respectively, are $K_e,K_o$ if
\begin{equation}\label{neumann}
 \alpha_0 K_e^2\left(1+\frac{K_e}{1+\alpha_0K_e}\right)>
 b_1^2(1+\alpha_0K_e),\qquad K_o=\frac{K_e+b_1}{1+\alpha_0K_e}.
\end{equation}
\end{lemma}
\begin{proof}
First work on a smooth convex domain. Write $\E_\Omega$ for expectation and $\mathcal L=-\Delta+\alpha_0 y\cdot\nabla$ with Neumann boundary conditions. On mean-zero functions its inverse is positive and self-adjoint. For a smooth centered $g$ with unit variance solve $\mathcal Lu=g$, normalizing $u$ to have mean zero, and put $V=\nabla u$,
$t=\E_\Omega|V|^2$. The weak equation reads
\begin{equation}\label{weakN}
 \E_\Omega g\phi=\E_\Omega V\cdot\nabla\phi,\qquad
 t=\E_\Omega gu .
\end{equation}
The Neumann Bochner formula on a weighted domain \cite{KoM} gives
\begin{equation*}
 1=\E_\Omega\|DV\|_{\HS}^2+\alpha_0t+
   \int_{\partial D}\mathrm{II}(\nabla_{\partial D}u,
                 \nabla_{\partial D}u)\dd\mu_{\partial D}.
\end{equation*}
Here $D$ denotes the domain, $\mu_{\partial D}$ uses the same normalizing constant and Gaussian density as the interior law, and the second fundamental form with outward normal is nonnegative on a convex boundary. We therefore have $\E_\Omega\|DV\|_{\HS}^2\le1-\alpha_0 t$. Reflection commutes with the boundary problem, so $u$ has the parity of $g$ and $V$ has the opposite parity.

Let $k$ be the optimal even constant. It equals the supremum of $t$ over even centered unit-variance $g$, by \eqref{weakN} and the spectral characterization of the inverse. The analogous fact holds for odd functions. For odd $g$, $V$ is even. Testing with linear functions gives $\E_\Omega V=\E_\Omega gY$ and $|\E_\Omega V|^2\le b_1$ by Cauchy--Schwarz in each unit direction. Hence
\begin{equation*}
 t\le b_1+k(1-\alpha_0 t).
\end{equation*}
If $\E_\Omega\nabla g=0$ as well, one may subtract $\E_\Omega V$ from $V$ in the test $\phi=g$. In this case
\begin{equation*}
 \frac1{\E_\Omega|\nabla g|^2}\le k(1-\alpha_0t),
 \qquad \frac1{\E_\Omega|\nabla g|^2}\le t .
\end{equation*}
The two bounds imply that odd tests with zero mean gradient have constant
$h=k/(1+\alpha_0 k)$.

Now take $g$ even. The symmetric matrix $D'=\E_\Omega DV$ is chosen so that the odd vector $V-D'Y$ has mean derivative zero. Put $q=\E_\Omega |D'Y|^2$. Applying the improved odd estimate to each component gives
\begin{equation*}
 t-2\E_\Omega V\cdot D'Y+q
 \le h(\E_\Omega\|DV\|_{\HS}^2-\|D'\|_{\HS}^2).
\end{equation*}
The test $\phi=Y^\T D'Y$ in \eqref{weakN} identifies the cross term on the left. The tilted law is even and log-concave. By Lemma~\ref{analytic}(Q) and the covariance bound,
\begin{equation*}
 \big|\E_\Omega g(Y^\T D'Y)\big|
 \le\sqrt{8\tr(\Sigma D'\Sigma D')}\le\sqrt{8b_1 q},
 \qquad \|D'\|_{\HS}^2\ge q/b_1 .
\end{equation*}
Maximization over $\sqrt q\ge0$ yields
\begin{equation*}
 t\le h(1-\alpha_0t)+
       \sup_{q\ge0}\{\sqrt{8b_1q}-(1+h/b_1)q\}
    = h(1-\alpha_0t)+\frac{2b_1^2}{b_1+h}.
\end{equation*}
Taking the supremum over $g$ replaces $t$ by $k$. As
$k-h(1-\alpha_0k)=2\alpha_0 k^2/(1+\alpha_0 k)$, it follows that
\begin{equation*}
 \frac{\alpha_0 k^2}{1+\alpha_0 k}
 \left(1+\frac{k}{1+\alpha_0 k}\right)\le b_1^2.
\end{equation*}
Both factors on the left increase. This proves $k\le K_e$, and the general odd bound follows since $(k+b_1)/(1+\alpha_0k)$ increases when $\alpha_0 b_1<1$.

For a general convex domain approximate it in Hausdorff distance by smooth symmetric convex domains. Their tilted covariances converge by dominated convergence, so one may use $b_1+\epsilon$ for all sufficiently close approximations. The strict inequality in \eqref{neumann} persists. The variance and energy inequalities for restrictions of smooth functions pass to the limit and then $\epsilon$ decreases to zero. Smooth restrictions are dense in the Sobolev space of a bounded convex domain, and symmetrizing preserves either parity. Each approximating law is even and log-concave, so \eqref{qv} applies throughout.
\end{proof}

For the law tilted by $\Omega$ take $\alpha_0=3/n$. In the finite range use the first $K_e$ in the progression $2.93+.012(n-79)+.01m$, $m=0,1,\ldots$, satisfying \eqref{neumann}. Section~\ref{large} uses a single power bound instead.

\subsection{Removing the tilt}
We state the recursion separately from its application. In this subsection $\mathcal K$ denotes the Poincar\'e constant of the appropriate parity. Fix $j=3,4,5$, put $l=Le^{u_j/n}$ and choose $1\le p\le2$. Define
\begin{align*}
 d'_j&=\frac{2n(j-1)!e^{u_j}}{(n-1)(n-3)l},\qquad
 c=\mathcal K/l^2,\qquad
 \beta=1-\frac{\mathcal K}{4n}(3p-1/p)^2,\\
 B_j&=\frac{4.5p}{2j-1}
        \left(\frac{2j-1}{(2j+1)p^2}\right)^j .
\end{align*}
In the finite range $u_j=1.4,4,6.3$ respectively, and $p$ runs over $1,1.1,\ldots,2$. In Section~\ref{large} use $u_3=0$ and $p=2$.

\begin{lemma}[Return to the angular law]\label{angularreturn}
For odd $j$ put $m=0$, $E_j=B_jH_j$. For $j=4$ take $m$ any upper bound on $M_4^2$, $E_j=2B_jH_j+9\sqrt v\,m$. Suppose $\mathcal K\le n$, $\beta>0$ and $20n^5/(3^{n-3}L^n)<10^{-6}$. In the even case require also $\beta>9\mathcal K\sqrt v/n$. A valid bound is
\begin{equation}\label{recursion}
 A_j=\frac{\beta m+cj^2(A_{j-1}+d'_j)+10^{-6}+\mathcal KE_j/n}
            {\beta+cj^2/n}.
\end{equation}
\end{lemma}
\begin{proof}
\emph{The centered test.}
For a unit trace-free tensor denote its polynomial by $P_j(X)=P[X^j]$ and put $T_{j-1}=P[X^{j-1},\cdot]$. Choose the constant $c_0$ so that
\begin{equation*}
 g(Y)=\frac{P_j(X)-c_0}{\sqrt{R\Omega}},\qquad
 c_0=\frac{\E[\sqrt{\Omega/R}\,P_j(X)]}{\E\sqrt{\Omega/R}}
\end{equation*}
has mean zero in the $\Omega$ law. This constant is zero for odd $j$. For even $j$ it can differ from $\bar P=\E_*P_j(X)$. The difference must be retained until the end of the argument.

Writing $\theta=Y/|Y|$ gives $\nabla R=\theta/\sqrt n$ and $D_YX=R^{-1}(I-\theta\theta^\T)$. Therefore
\begin{equation*}
 \nabla g=\frac1{\sqrt{R\Omega}}\left[
 \frac{j}{R}(I-\theta\theta^\T)T_{j-1}
 +\frac{3R-R^{-1}}{2\sqrt n}(P_j-c_0)\theta\right].
\end{equation*}
The two terms are orthogonal and $\theta\cdot T_{j-1}=P_j/\sqrt n$. Multiply the Poincar\'e inequality for $g$ by $\E\Omega/b_*$. Its left side becomes $\E_*(P_j-c_0)^2$. On the right we get
\begin{align}
 \mathcal K j^2\E_*\!\left[R^{-2}
            (|T_{j-1}|^2-P_j^2/n)\right]
 +\frac{\mathcal K}n\E_*\!\left[\omega(R)(P_j-c_0)^2\right],
 \qquad \omega(r)=\frac{(3r-r^{-1})^2}{4}.\label{twoder}
\end{align}
All these tests are legitimate in the Sobolev space. For example the square of the derivative of a cutoff at radius $\epsilon$ times $g^2$ has integral $O(\epsilon^{n-3})$ in the annulus $[\epsilon,2\epsilon]$, since $g^2=O(R^{-1})$. This tends to zero.

\emph{The tangential term.}
The factor multiplying $R^{-2}$ is nonnegative. Replace $R^{-2}$ by $l^{-2}$ and bound only the excess below $l$, dropping the negative part of the angular factor in the excess. Since $\E_*|T_{j-1}|^2\le A_{j-1}$, the result is at most
\begin{equation*}
 cj^2\left(A_{j-1}-\E_*P_j^2/n+
              \E_*[((l/R)^2-1)_+|T_{j-1}|^2]\right).
\end{equation*}
By \eqref{pairing} the uniform spherical mean of $|T_{j-1}|^2$ is at most $(j-1)!$. Formula \eqref{ballmaj} bounds the last expectation by
\begin{equation*}
 \frac{n(j-1)!}{L^n}\int_0^l r^{n-2}\big((l/r)^2-1\big)\dd r
    =\frac{2n(j-1)!l^{n-1}}{(n-1)(n-3)L^n}=d'_j .
\end{equation*}

\emph{The radial term.}
For $1/3\le r\le p$ we have $\omega(r)\le\omega(p)$, since $3r-r^{-1}$ is increasing, takes value $-2$ at $1/3$ and is at least $2$ at $p$. For $r>p$,
$\omega(r)-\omega(p)\le9(r^2-p^2)/4$. In the polynomial part of the excess we need the maximum of
\begin{equation*}
 F_{j,p}(r)=\frac94(r^2-p^2)r^{-2j-1},\qquad r\ge p .
\end{equation*}
Its derivative has the sign of $(2j+1)p^2-(2j-1)r^2$. Thus
\begin{equation}\label{exactBj}
 \max_{r\ge p}F_{j,p}(r)
 =F_{j,p}\left(p\sqrt{\frac{2j+1}{2j-1}}\right)
 = B_j\sqrt{\frac{2j-1}{2j+1}}\le B_j .
\end{equation}
The last, relaxed bound is used in the numerical verification. Since $P_j(X)=R^{-j}P_j(Y)$ and $\E_*$ introduces a further factor $R^{-1}/b_*$, this proves
\begin{equation*}
 \tfrac94\E_*[(R^2-p^2)_+ P_j(X)^2]\le B_j H_j .
\end{equation*}
At the other end, for $r<1/3$, $\omega(r)\le1/(4r^2)$ and $|P_j-c_0|\le2n^{j/2}$. By \eqref{ballmaj} the omitted term including $\mathcal K/n$ is bounded by
\begin{equation*}
 \frac{\mathcal K n^j}{L^n}\frac{3^{3-n}}{n-3}
 \le\frac{20 n^5}{3^{n-3}L^n}<10^{-6}.
\end{equation*}

\emph{Absorption of the difference of means.}
Move the radial term with coefficient $\omega(p)$ to the left. For odd $j$ this leaves $\beta\E_*P_j^2$, and the upper radial excess after removing $\mathcal K/n$ is at most $B_jH_j$. For even $j$ we have
\begin{align*}
 \E_*(P_j-c_0)^2&=\E_*P_j^2-\bar P^2+(c_0-\bar P)^2,\\
 \E_*(R^2-p^2)_+&\le\E(R^2-1)_+\le\sqrt v.
\end{align*}
The second line uses $R\ge p\ge1$ on the set of integration and $b_*\ge1$. Applying $(P_j-c_0)^2\le2P_j^2+2c_0^2$ only in the excess and then $c_0^2\le2\bar P^2+2(c_0-\bar P)^2$, the upper radial excess is bounded by
\begin{equation*}
 2B_jH_j+9\sqrt v\,\bar P^2+9\sqrt v\,(c_0-\bar P)^2 .
\end{equation*}
It follows that
\begin{align*}
 (\beta+cj^2/n)\E_*P_j^2
   +(\beta-9\mathcal K\sqrt v/n)(c_0-\bar P)^2
 \le \beta m+cj^2(A_{j-1}+d'_j)+10^{-6}+\mathcal KE_j/n .
\end{align*}
We used $\bar P^2\le M_4^2\le m$. The extra square on the left is nonnegative by hypothesis. This proves \eqref{recursion} and also shows why the bound on $M_4$ from the degree-four heat estimate can be inserted without circularity.
\end{proof}

\subsection{The directional cubic}
Let $e$ be fixed. Contracting $\tf\E_* X^{\otimes4}$ with $e$ in one slot gives a trace-free cubic tensor $D_e$. Its norm equals
\begin{equation*}
 m_e=\sup_{\|P\|_{\HS}=1,\ \tf P=P}|\E_*X_eP[X^3]|.
\end{equation*}
Indeed the trace of $\E_*X^{\otimes4}$ is $nI$ because $|X|^2=n$ and $\E_*XX^\T=I$. The tensor removed to make it trace-free is
\begin{equation*}
 \frac{n}{n+2}
 \big(\delta_{ij}\delta_{kl}+\delta_{ik}\delta_{jl}+
        \delta_{il}\delta_{jk}\big)_{ijkl}.
\end{equation*}
It vanishes upon contraction with $e$ and a trace-free cubic. Ignore the zero case and take $P=D_e/\|D_e\|_{\HS}$, so $\E_*X_eP[X^3]=m_e$.

For $0\le s\le10$ repeat Lemma~\ref{angularreturn} with the odd test $F=P[X^3]+sX_e$. The tangential numerator is
\begin{equation*}
 |3P[X^2,\cdot]+se|^2-\frac1n(3P[X^3]+sX_e)^2 .
\end{equation*}
The expectation of the mixed term in the first square is $6sP[I,e]=0$ by angular normalization. In the excess below $l$ one bounds the entire first square, which is nonnegative, by extending its integral to the full ball with the same radial weight. Now its mixed term vanishes by spherical averaging. The excess from the constant vector $se$ is bounded by $s^2 d'_3/2$, since the spherical bound for a unit constant vector is one and the coefficient in $d'_3$ includes $2!$.

Next use $\E_* X_e^2=1$ and project both remaining squares onto $X_e$. This gives $\E_*F^2\ge(m_e+s)^2$ and $\E_*(3P[X^3]+sX_e)^2\ge(3m_e+s)^2$. The latter estimate is applied after the subtraction has been moved to the left. For the upper radial excess take the triangle inequality in the space with squared norm $\frac94\E_*[(R^2-p^2)_+|\cdot|^2]$, using \eqref{exactBj} for $j=3,1$. On $R<1/3$ use $|F|\le2n^{3/2}$. We obtain
\begin{equation}\label{mixbound}
\begin{split}
 \beta(m_e+s)^2+\tfrac cn(3m_e+s)^2
 &\le c[9A_2+s^2+d'_3(9+s^2/2)]+10^{-6}\\
 &\quad+\tfrac{\mathcal K}n(\sqrt{B_3 H_3}+s\sqrt{B_1 H_1})^2 .
\end{split}
\end{equation}
Here $\mathcal K=K_o$ and the other parameters are those for $j=3$. The linear term in $m_e$ on the left is retained. To implement the estimate subtract $(\beta+c/n)s^2$ from the right side and call the result $F_0$. Set $A=\beta+9c/n$ and $B=(\beta+3c/n)s$. For $F_0>0$,
\begin{equation*}
                 m_e\le\frac{\sqrt{B^2+AF_0}-B}{A}.
\end{equation*}
The verifier takes the least such bound over $s=0,.5,\ldots,10$ and the admissible $p$ and uses its square in \eqref{dir}.

\section{Uniform row integrals}\label{rows}
\subsection{Two one-dimensional comparisons}
We use the following elementary form of a crossing argument. Let $p,q$ be probability densities on the positive half-line, $p/q$ log-concave on the support of $q$, with $q>0$ wherever $p>0$. Suppose the second moment of $p$ is no larger than that of $q$. For any increasing convex function $F$ for which the integrals exist,
\begin{equation}\label{crossing}
             \int_0^\infty F(x^2)(p(x)-q(x))\dd x\le0 .
\end{equation}
Indeed the set where $p>q$ is an interval. A single crossing from below would give a strictly larger second moment. At a single crossing from above subtract the value of the test there and use monotonicity. For two crossings $a<b$, let $L$ interpolate $F$ at $a^2,b^2$. The function $F(x^2)-L(x^2)$ is nonpositive between the crossings and nonnegative elsewhere. Its integral against $p-q$ is nonpositive. The integral of $L(x^2)$ against $p-q$ is also nonpositive by the sign of the slope. This proves \eqref{crossing}.

For the absolute value of an even log-concave variable of variance $\sigma_0^2$, take $q$ exponential with rate $\sqrt 2/\sigma_0$. Its second moment agrees with that of $p$ and the ratio is log-concave. Unless $p=q$, there must be two crossings and $p(0)\le q(0)$ for the continuous representatives at zero. The density of the original variable at zero is therefore at most $1/(\sqrt 2\,\sigma_0)$. Taking $F(t)=t^{j/2}$ gives, for $\sigma_0^2\le\alpha$,
\begin{equation*}
                 \E|Y_e|^j\le j!(\alpha/2)^{j/2},\qquad j\ge2.
\end{equation*}

For the absolute projection of a uniform point on a symmetric convex body, let $D_e$ be the right endpoint of the support. The density $p$ has concave $(n-1)$st root by Brunn--Minkowski. Compare with $q(x)=(n/D_e)(1-x/D_e)_+^{n-1}$. For $0\le x<y<D_e$, concavity implies
\begin{equation*}
 p(y)^{1/(n-1)}\ge\frac{D_e-y}{D_e-x}\,p(x)^{1/(n-1)} .
\end{equation*}
Hence $p/q$ is nondecreasing, so $p$ has second moment at least that of $q$, namely $2D_e^2/[(n+1)(n+2)]$. Taking the supremum of $D_e$ over $e$ and recalling $R=|Y|/\sqrt n$ proves
\begin{equation}\label{supp}
              R^2\le \alpha(1+2/n)(n+1)/2.
\end{equation}

\subsection{A bound uniform in the row direction}

For $47\le n\le474$, $k=7,8$, put $q=|Y\cdot v|/\sqrt n$, $h^2=R^2-q^2$. The row of Lemma~\ref{tail} has the following expression,
\begin{equation*}
 \E_*\frac{|\theta\cdot v|^k}{(1-(\theta\cdot v)^2)^{3/2}}
 =\frac1{b_*}\E\frac{q^kR^{2-k}}{h^3}
 \le \E\frac{q^kR^{2-k}}{h^3}.
\end{equation*}
The singularity is along the line through $v$. We separate a thin cylinder about that line from the range in which we can compare marginal densities. Define
\begin{equation*}
 J_0=2.05,\quad H=(\log(n/60))_+,\quad \nu=11+4H,\quad \nu_0=29+6H,
 \quad l=Le^{-\nu/n},\quad l_0=Le^{-\nu_0/n}.
\end{equation*}
Set $g(q)=y(y/(1+y))^{(k-2)/2}$, $y=q^2/l^2$, and $B_0=\int_0^\infty e^{-tx-1.5x^2/n}\dd x$. Choose $t$ starting at $1.32$ and decreasing by $.01$ until the density proportional to this integrand has second moment greater than $b_1$. We bound $\mathcal T_k$ by adding the three contributions below.
\begin{align}
 &\frac{[1+(e^{1.5}-2.5)v]e^{1.5(l^2-1)}}{l B_0}
       \int_0^\infty e^{-tx}g(x/\sqrt n)\dd x,\label{rowone}\\
 &\frac{.31(n-1)\sqrt n\,e^{-\nu}}{l^2}
 \left(\frac1{n-k-2}-\frac1{n-1}\right)\int_0^{J_0}g(q)\dd q,\label{rowtwo}\\
 &\frac{k!(\alpha/(2n))^{k/2}}{J_0^{k-2}l_0^3}
       +\frac{4n^2(n-1)e^{-\nu_0}}{(n-4)l_0^4}.\label{rowthree}
\end{align}

To prove \eqref{rowone}, first take $R\le J_0$, $h\ge l$. After division by $\Omega$ the integrand is bounded by its value at $h=l$ with the same $q$. Indeed for $d=h^2-l^2$ the logarithm of the ratio in this direction is at least
\begin{equation*}
 \tfrac32\log(1+d/l^2)-\tfrac{k-2}2\log(1-d/J_0^2)-1.5d\ge0.
\end{equation*}
The derivative is nonnegative since $(\sqrt3+\sqrt{k-2})^2>3(l^2+J_0^2)$. In the $\Omega$ law the absolute marginal divided by the comparison density is log-concave by integrating the Gaussian weight over parallel sections and applying Pr\'ekopa's theorem. Indeed the Gaussian factor $e^{-1.5x^2/n}$ cancels in the ratio, and $e^{tx}$ adds only an affine term to its logarithm. Apply \eqref{crossing} to $g(x/\sqrt n)e^{1.5x^2/n}$. To check convexity in $x^2$ put $a=(k-2)/2$ and $G(y)=y^{1+a}(1+y)^{-a}$. Then
\begin{equation*}
 G'(y)=\left(\frac y{1+y}\right)^a
       \left(1+\frac a{1+y}\right),\qquad
 G''(y)=a(1+a)y^{a-1}(1+y)^{-a-2}.
\end{equation*}
The product with a nonnegative increasing exponential preserves both inequalities. At $h=l$, the original integrand equals $g(q)/l$. Dividing by $\Omega$ inserts the factor $e^{1.5(l^2-1)}e^{1.5x^2/n}$ for $x=\sqrt n q$. The second exponential cancels against the Gaussian part of the comparison density. Multiplication by the bound for $\E\Omega$ gives \eqref{rowone}.

When $h<l$ and $R\le J_0$, supplement the same bound by $l^{-1}g(q)[(l/h)^{k+1}-1]$. This follows by comparing powers at $h=l$ and observing that $\Omega$ increases as $h$ decreases. The joint density in $q,h$ is at most
\begin{equation*}
 \frac{2\kappa_{n-1}}{\kappa_n}(n/(n+2))^{n/2}
          \frac{(n-1)h^{n-2}}{L^n}
 \le .31\sqrt n\,\frac{(n-1)h^{n-2}}{L^n}.
\end{equation*}
The factor $.31$ is checked for every dimension by the gamma ratio in \file{JointCone.py}. The radial integral of the extra term, before multiplication by the density constant, is
\begin{equation*}
 \int_0^l h^{n-2}\big[(l/h)^{k+1}-1\big]\dd h
   = l^{n-1}\left(\frac1{n-k-2}-\frac1{n-1}\right).
\end{equation*}
Since $l^n/L^n=e^{-\nu}$ and $q\le J_0$, this gives \eqref{rowtwo}.

Finally for $R>J_0$, use the marginal moment estimate on $h\ge l_0$. On $h<l_0$ use $R^2\le2n$ from \eqref{supp} and $\Prob(h<y)\le2ny^{n-1}/L^n$ by integrating the cylinder of length $2\sqrt{2n}$ in units of $\sqrt n$. For a distribution function $P(y)=\Prob(h\le y)$ satisfying $P(y)\le c y^{n-1}$, integration by parts gives
\begin{equation}\label{cylint}
 \E[h^{-3}\one_{h\le l_0}]
 =l_0^{-3}P(l_0)+3\int_0^{l_0}y^{-4}P(y)\dd y
 \le c\,\frac{n-1}{n-4}\,l_0^{n-4}.
\end{equation}
Use $q^k R^{2-k}\le R^2\le2n$ in this estimate to obtain the second term of \eqref{rowthree}. The same formula with $l_0$ replaced by $x$ gives the cylindrical term in Section~\ref{large}.

\subsection{Enclosing the integrals}
For $i=0,2$ define
\begin{equation*}
 B_{i,m}(t)=\sum_{r=0}^m
         \frac{(-1.5/n)^r(i+2r)!}{r!\,t^{i+2r+1}}.
\end{equation*}
Taylor's formula with integral remainder gives lower and upper bounds at $m=15,14$, respectively, for the integral of $x^i e^{-tx-1.5x^2/n}$ over $x\ge0$. These signs hold on the entire half-line, including where the terms of the finite sum increase. For the chosen $t$ the checks are $B_{0,15}>0$ and $B_{2,15}>b_1B_{0,14}$. Thus $B_{0,15}$ is a lower bound for $B_0$ and the normalized comparison law has the required second moment.

For \eqref{rowone} change variables to $w=tx$ and put $w_i=i/64$. Integrate the exponential on each subinterval and use monotonicity for $g$. On the tail use $g(q)\le q^2/l^2$. The complete upper bound for the integral is
\begin{equation*}
 \frac1t\left[(e^{1/64}-1)
 \sum_{i=1}^{4096}e^{-w_i}g\left(\frac{w_i}{t\sqrt n}\right)
       +\frac{e^{-64}(64^2+128+2)}{t^2 n l^2}\right].
\end{equation*}
For \eqref{rowtwo}, monotonicity again permits the $160$ right endpoint rectangles of equal width on $[0,J_0]$. The estimates depend on the direction only through the uniform moment and support bounds. They can therefore be used before taking the supremum in $\mathcal T_k$.

\section{Finite verification and reproducibility}\label{verification}
The archive \file{BP8_Verification.zip} includes a verifier, integer certificate data and the output of two runs. All decimal constants in the inequalities are rational. To reproduce the checks, extract the archive and run
\begin{center}
\file{python -B verify.py 192}\qquad\file{python -B verify.py 256}
\end{center}
with Python and \file{python-flint}, with assertions enabled. The recorded runs use Python 3.12.16 and \file{python-flint} 0.9.0. The code uses rational arithmetic for polynomials and Arb ball arithmetic \cite{Arb,Tucker} for enclosures. A strict comparison is accepted only when certified by the enclosure. Floating point values used to select candidate parameters or display results do not certify any strict comparison. The checks consist of the following steps.

\subsection{Univariate comparisons}
The files \file{common.py} and \file{five.py} check Appendix~\ref{transportproof}. In a smooth interval $[p,q]$ a midpoint bound for a function $F$ is enlarged by $(q-p)\sup|xF'|/(2p)$ when $p>0$. The absolute entropy test takes $404$ intervals, and the two compact pieces for the coefficient five take $48$ and $96$ intervals. Signs on the omitted half-lines follow from the analytic comparisons in that appendix. The file \file{ends.py} checks \eqref{testfirst} for $3\le n\le22$ using $\kappa_n=2\pi\kappa_{n-2}/n$. The checks for $23\le n\le52$ with the second exponent in \eqref{zeta} are in \file{check.py}.

For a polynomial of degree $d$ with coefficients $a_i$ in powers of $(x-p)/(q-p)$, the Bernstein coefficients have signs given by
\begin{equation*}
                 \sum_{i=0}^j\binom{d-i}{j-i}a_i,\qquad 0\le j\le d.
\end{equation*}
Nonnegative coefficients certify nonnegativity on the closed interval since the Bernstein basis functions are nonnegative and sum to one \cite{Lorentz}. The program subdivides if necessary. In \eqref{floor} the denominator is cleared after checking $p_2\ge1/10$, and the upper approximation to $M$ is verified directly. In \eqref{pair} the polynomial for the lower range is reduced by $10^{-10}$ before this check. On the other range the code encloses the derivative after substitution of $r=k\sqrt{\widehat X(z')}$, using the midpoint estimate with $\sup|F'|$. This accounts for the continuum of possible radii.

\subsection{Coverage of the matrix comparison}
The files in \file{cells} specify rational parameters, with denominators documented in the supplement. Each row specifies an interval for $1-\gamma$, a test \eqref{pair} when needed, the parameters $w_0,\beta,R_*,\ell$ and an ordered list of intervals in $q$. The endpoints are tested for adjacency, starting at $d_n$ and ending at $.026$ for $1-\gamma$, and from $w_0$ through $1$ for $q$. To verify \eqref{dual} on an interval in $x$, take a tangent lower bound on its convex right side and a secant upper bound for $-\log(x+\ell)$. When the relative entropy term is used, a tangent to the untruncated function on the appropriate side of $[p,p']$ is a lower bound. Otherwise replace that nonnegative term by zero. The two resulting affine functions are compared at both endpoints, bisecting if necessary. This avoids evaluation of logarithmic singularities at zero and one. The possible values of $u$ in \eqref{quant} are $.09,.13,.17,.21,.25,.30$.

In the main comparison there are $188$ intervals for $1-\gamma$ and $993$ intervals for $q$, including $354$ using \eqref{quant}. The additional six comparisons in \file{near.json} use $12$ intervals for $q$. The first group starts with $\beta=.0813$ when $d_n=0$. The additional group starts with $\beta=.1003$. Both relaxations are checked against the exponential bounds of Lemma~\ref{first}. Every determinant comparison is strict. No assumption on the location of a worst eigenvalue is needed.

For example, the first row in dimension $23$ covers $0\le1-\gamma\le.004$. It takes $w_0=.94854760$, $\beta=.0813$, $R_*=1.07460484$, $\ell=.009$ and a single interval $[w_0,1]$ for $q$. Its coefficients in \eqref{dual} are
\begin{equation*}
 (a_1,b_1,c_1,e_1)=(.052356845,-1.064588046,.729980418,.607548589).
\end{equation*}
This row has no quantile terms. Its rational witnesses can be checked directly.

\subsection{Harmonic estimates}
For each of the $428$ dimensions in Sections~\ref{position}--\ref{finitehigh}, \file{High.py} recomputes the constants and checks \eqref{barrierineq} before the endpoint estimate. It imports \file{Position.py}, \file{Tilt.py}, \file{Moments.py} and \file{JointCone.py}. The file \file{summary.csv} gives rounded diagnostics. At $n=475$, \file{ends.py} certifies the following upper bounds.
\begin{center}
\begin{tabular}{cccccc}\toprule
$A_2$&$A_3$&$u_4$&$d_3$&$d_5$&$R_{\ge6}$\\\midrule
$12.700$&$1284.20$&$.09026$&$.01015$&$.04446$&$.45180$\\\bottomrule
\end{tabular}
\end{center}
The code verifies the scalar bounds at this endpoint. Section~\ref{large} extends the majorants to all real $s\ge1$ by monotonicity.

\section*{Acknowledgments}
I am deeply grateful to Professor Dacheng Tao for hosting me at Nanyang Technological University and for giving me the freedom to pursue my own research interests. His kindness and generosity have made my time in Singapore especially happy and rewarding. I also thank ChatGPT for the many stimulating conversations that made working on this problem such a pleasure.

\section*{AI Disclosure}
I used GPT Astra 6.3 (Extra High) to discuss ideas, to assist with mathematical derivations (particularly in developing techniques for quantitative estimates), and to help with the writing of this paper. I have carefully checked all the proofs, with particular attention to those parts developed with substantial AI assistance. I take full responsibility for the correctness of this paper as a whole.

\bibliographystyle{amsalpha}
\bibliography{references}
\end{document}